\documentclass[11pt,a4paper]{article}
\usepackage[utf8]{inputenc}
\usepackage[T1]{fontenc}
\usepackage{lmodern}
\usepackage{authblk}
\usepackage{graphicx}
\usepackage{url}
\usepackage[authoryear,round,semicolon]{natbib}
\usepackage{microtype}
\usepackage{booktabs}
\usepackage{amsmath,amssymb,amsthm,mathtools}
\usepackage{amsfonts}
\usepackage{nicefrac}
\usepackage{xcolor}
\usepackage{enumitem}
\usepackage{needspace}
\usepackage{placeins}
\usepackage[margin=1in]{geometry}
\definecolor{linkblue}{RGB}{0,70,140}
\usepackage[
  colorlinks=true,
  linkcolor=linkblue,
  citecolor=linkblue,
  urlcolor=linkblue,
  filecolor=linkblue,
  pagebackref=true,
  bookmarksnumbered=true,
  bookmarksopen=true,
  bookmarksopenlevel=1,
  pdflang={en-GB}
]{hyperref}
\renewcommand*{\backref}[1]{}
\renewcommand*{\backrefalt}[4]{%
  \ifcase#1\relax
  \or\space(Cited on page~#2.)%
  \else\space(Cited on pages~#2.)%
  \fi
}
\usepackage[nameinlink,noabbrev]{cleveref}
\allowdisplaybreaks[1]

\makeatletter
\let\preprintsection\section
\renewcommand{\section}{\@ifstar{\preprintsection*}{\Needspace{6\baselineskip}\preprintsection}}
\makeatother
\numberwithin{equation}{section}

\usepackage{aliascnt}
\newtheorem{theorem}{Theorem}[section]
\newcommand{\sharedtheorem}[2]{%
  \newaliascnt{#1}{theorem}\newtheorem{#1}[#1]{#2}\aliascntresetthe{#1}}
\sharedtheorem{proposition}{Proposition}
\sharedtheorem{lemma}{Lemma}
\sharedtheorem{corollary}{Corollary}
\sharedtheorem{definition}{Definition}
\sharedtheorem{remark}{Remark}
\newtheorem{assumption}{Assumption}[section]
\crefname{theorem}{Theorem}{Theorems}
\Crefname{theorem}{Theorem}{Theorems}
\crefname{proposition}{Proposition}{Propositions}
\Crefname{proposition}{Proposition}{Propositions}
\crefname{lemma}{Lemma}{Lemmas}
\Crefname{lemma}{Lemma}{Lemmas}
\crefname{corollary}{Corollary}{Corollaries}
\Crefname{corollary}{Corollary}{Corollaries}
\crefname{assumption}{Assumption}{Assumptions}
\Crefname{assumption}{Assumption}{Assumptions}
\crefname{definition}{Definition}{Definitions}
\Crefname{definition}{Definition}{Definitions}
\crefname{remark}{Remark}{Remarks}
\Crefname{remark}{Remark}{Remarks}
\crefname{equation}{Equation}{Equations}
\Crefname{equation}{Equation}{Equations}
\crefname{section}{Section}{Sections}
\Crefname{section}{Section}{Sections}
\crefname{figure}{Figure}{Figures}
\Crefname{figure}{Figure}{Figures}

\hypersetup{
  pdftitle={Whole-space approximation and regression with ReLU networks},
  pdfauthor={Hien Duy Nguyen, Jacob Westerhout, TrungTin Nguyen, Xin Guo}
}

\title{Whole-space approximation and regression with ReLU networks}
\author[a,b]{Hien Duy Nguyen}
\author[c]{Jacob Westerhout}
\author[d,e]{TrungTin Nguyen}
\author[c]{Xin Guo}
\affil[a]{Department of Mathematical and Physical Sciences, School of Computing, Engineering and Mathematical Sciences, La Trobe University, Melbourne, Victoria 3086, Australia}
\affil[b]{Division of Industrial and Mathematical Statistics, Institute of Mathematics for Industry, Kyushu University, 744 Motooka, Nishi-ku, Fukuoka 819-0395, Japan}
\affil[c]{School of Mathematics and Physics, Faculty of Science, The University of Queensland, St Lucia, Brisbane, Queensland 4072, Australia}
\affil[d]{School of Mathematical Sciences, Faculty of Science, Queensland University of Technology, Brisbane, Queensland 4000, Australia}
\affil[e]{ARC Centre of Excellence for the Mathematical Analysis of Cellular Systems (MACSYS), Queensland University of Technology, Brisbane, Queensland 4000, Australia}

\date{}

\hypersetup{allcolors=black}

\begin{document}
\maketitle

\begin{abstract}
We study approximation and least squares regression on $\mathbb R^d$ via rectified linear unit (ReLU) networks. For functions with bounded $\mathcal W^{s,p}(\mathbb R^d)$ and $\mathcal L^1(\mathbb R^d)$ norms, where $0<s\le1$ and $1<p<\infty$, we obtain explicit approximation rates using linear combinations of location-scale tent function kernels constructed from ReLUs. In particular, for $p=2$, these constructions are realised by networks with two hidden layers whose $\mathcal L^2(\mathbb R^d)$ approximation error is of order $N^{-s/(2s+d)}$ in the number of hidden units $N$. The rate is sharp over the location-scale family of tent function kernels, whereas a common compact support permits the faster rate of $N^{-s/d}$. Using the same kernels, we propose an adaptive ReLU regression estimator for bounded Sobolev targets and fully supported designs with locally regular log-density and exponential tails. The estimator has expected squared prediction error that is of near-minimax order $n^{-2s/(2s+d)}$ up to a logarithmic factor in sample size $n$. When the design density is known, we can also construct an oracle estimator that attains this minimax rate without the logarithm under an additional integrated second-moment condition. These estimators are realisable as ReLU networks with fixed depth and $O(n)$ hidden units.
\end{abstract}


\thispagestyle{plain}

\section{Introduction}
\label{sec:intro}
\label{sec:Lit-review}

Let $f\in\mathcal W^{s,p}(\mathbb R^d)\cap\mathcal L^1(\mathbb R^d)$, where $0<s\le1$ and $1<p<\infty$, and suppose that
\[
 \|f\|_{\mathcal W^{s,p}}\le L,
 \qquad \|f\|_1\le A.
\]
Here $\mathcal W^{s,p}$ denotes the Sobolev space of order $s$, $\mathcal L^p$ is the Lebesgue space, and $L,A>0$ are fixed bounds. We consider the approximation of $f$ by rectified linear unit (ReLU) networks in the $\mathcal L^p(\mathbb R^d)$ norm. Approximation on a fixed compact domain is classical, with qualitative results establishing density of neural networks in continuous-function spaces, and quantitative results relating the approximation error to network size and target smoothness in the works of \citet{cybenko1989approximation,hornik1989multilayer,yarotsky2017error,shen2022optimal}.

In \citet{wang2022unbounded}, it was established that ReLU networks with two hidden layers are dense in $\mathcal L^p(\mathbb R^d)$ by constructing tent function kernels realised by two layers of ReLUs and applying radial-basis approximation techniques via their location-scale family. Their result is qualitative in the sense that, for any prescribed accuracy, it establishes the existence of a sufficiently large network that attains that accuracy. For the Sobolev class under consideration, we improve upon their result by obtaining quantitative rates. In particular, when $p=2$, we show that there exists a linear combination $g_m$ of $m$ location-scale tent function kernels such that
\[
 \|f-g_m\|_2\le C m^{-s/(2s+d)}.
\]
Each tent function can be realised with $2d+1$ hidden units, so the same rate exponent holds in the total number $N=(2d+1)m$ of hidden units of the approximator network.

We also prove that this $\mathcal L^2$ rate is sharp for linear combinations of location-scale tent functions with signed coefficients. The lower bound extends beyond ReLU tent functions and also applies to polynomial and continuous piecewise-affine transformations of ReLU kernels. For the polynomial transformations, when all target functions are supported on a common compact set, the same kernels attain the faster rate $m^{-s/d}$, demonstrating a distinction from the whole-space setting.

As a second objective, we construct ReLU network estimators from $n$ independent and identically distributed (IID) observations of $(X,Y)$ under the regression model $Y=f(X)+\xi$, where $X$ has probability measure $\mu$ on $\mathbb R^d$ and $\xi$ is an error with conditional mean zero given $X$, and consider their performance in terms of the expected squared $\mathcal L^2(\mu)$ error. In this regression setting, our target remains in the class of bounded $\mathcal W^{s,2}(\mathbb R^d)$ functions, although we no longer require the $\mathcal L^1(\mathbb R^d)$ norm bound imposed in the approximation problem. Using the same tent function kernels, we form a stabilised Nadaraya--Watson-type (NW-type) estimator \citep{nadaraya1964estimating,watson1964smooth,kohler2009unbounded} with a data-dependent bandwidth. For $f$ in the class of bounded Sobolev functions and a class of fully supported designs with locally regular log-densities and exponential tails, the estimator attains the rate $n^{-2s/(2s+d)}$ up to a logarithmic factor and is adaptive to unknown smoothness and bounds. We further demonstrate that such estimators can be realised as ReLU networks with $O(n)$ hidden units.

In addition, when the covariate density is known, we construct two oracle estimators via inverse-density weighting. The first, a density-threshold oracle estimator, has the same risk bound as the NW-type estimator under the same assumptions, while the second attains the classical minimax rate $n^{-2s/(2s+d)}$ \citep{stone1982optimal} under an additional integrated second-moment condition.

\subsection{Related work}

Quantitative neural approximation has been studied for deep ReLU networks on compact domains by \citet{yarotsky2017error,yarotsky2018optimal,shen2022optimal}, and in the setting of shallow networks under Fourier, variation-norm and related regularity conditions by \citet{barron1993universal,siegel2025zonoids,yang2024optimal,mao2026radon}. In the whole-space setting, \citet{neufeld2025universal} provide rates for Fourier-regular targets in weighted spaces. In contrast, we consider approximation in the unweighted $\mathcal L^p(\mathbb R^d)$ norm subject to a bound on the $\mathcal L^1$ norm of the target function.

Our linear combinations of kernels can be considered as radial-basis-function networks. Their qualitative approximation properties are related to the results of \citet{park1991universal,park1993approximation} and to the study of approximation by location-scale mixtures \citep{nguyen2020finite,nguyen2022location}. Our upper bound follows the convolution and discretisation approach of \citet{nguyen2026mixtures}, using the classical combination of approximate identities \citep{cheney2009course} and finite convex approximation \citep{donahue1997rates}.

Existing lower bounds for neural network and radial-basis classes also concentrate on compact domains \citep{maiorov2001lower,maiorov2003radial,lin2016spherical}, whereas we obtain a lower bound for radial-basis constructions via our tent function kernels on all of $\mathbb R^d$.

Regarding regression, \citet{gyorfi2002distribution} provide a comprehensive treatment of local-averaging, neural-network and radial-basis estimators. For bounded designs, near-minimax squared-error rates for ReLU network estimators have been obtained in the setting of sparse deep networks \citep{schmidt2020nonparametric}, fully connected deep networks \citep{kohler2021rate}, norm-constrained shallow networks \citep{yang2024jmlr}, and fixed-depth sieves \citep{fabozzi2025asymptotic}. On unbounded designs, \citet{kohler2009unbounded} obtain a logarithm-free rate for estimating bounded H\"older functions using a location-dependent bandwidth chosen with knowledge of the smoothness and a covariate moment order. We instead assume integrated Sobolev smoothness and select a single scale adaptively from a calibration sample by applying median-of-means to squared-loss differences, following the approaches of \citet{lugosi2019survey,lugosi2020tournaments,kwon2021mom}. Other approaches in this setting include known-design warped kernel estimators \citep{chagny2019warped} and locally adaptive nearest-neighbour estimators \citep{zhao2019adaptive}.

\subsection{Organisation of the paper}

The manuscript proceeds as follows. \Cref{sec:approximation} establishes the approximation rates and presents the network representation of the tent functions. We construct and analyse the regression estimators, together with their ReLU realisations, in \cref{sec:least-squares}. \Cref{sec:numerical} provides a short numerical demonstration, and conclusions are drawn in \cref{sec:discussion}. The appendices contain technical results and proofs.

\section{Approximation theory}
\label{sec:approximation}
\label{sec:setup}

\subsection{Notational preliminaries}
\label{sec:function-spaces}

For $1\le p<\infty$, let $\mathcal L^p(\mathbb R^d)$ denote the Lebesgue space with norm $\|f\|_p=(\int_{\mathbb R^d}|f(x)|^p\,\mathrm dx)^{1/p}$, and let $\|f\|_\infty$ be the essential-supremum norm. We write $p'=p/(p-1)$ when $1<p<\infty$. For $0<s<1$, the fractional Sobolev space $\mathcal W^{s,p}(\mathbb R^d)$ has norm
\begin{equation}
 \|f\|_{\mathcal W^{s,p}}
 =\left(\|f\|_p^p+[f]_{\mathcal W^{s,p}}^p\right)^{1/p},
 \qquad
 [f]_{\mathcal W^{s,p}}^p
 =\int_{\mathbb R^d}\int_{\mathbb R^d}
 \frac{|f(x)-f(y)|^p}{\|x-y\|_2^{d+sp}}\,\mathrm dx\,\mathrm dy.
 \label{eq:sobolev-norm}
\end{equation}
At $s=1$, we use $\mathcal W^{1,p}(\mathbb R^d)$ with norm
\[
 \|f\|_{\mathcal W^{1,p}}
 =\left(\|f\|_p^p+\sum_{r=1}^d\|\partial_r f\|_p^p\right)^{1/p},
\]
where $\partial_r f$ is the weak partial derivative in coordinate $r$. Write $\sigma(t)=t_+=\max\{t,0\}$ and $\|x\|_1=\sum_{r=1}^d|x_r|$. Throughout, $C$ denotes a positive constant that may depend on fixed model parameters and may change from line to line, but is independent of $m,n,\nu$, and $R$ unless stated otherwise. We write $a_n\lesssim b_n$ when $a_n\le Cb_n$, and $a_n\asymp b_n$ when both $a_n\lesssim b_n$ and $b_n\lesssim a_n$.

\subsection{Whole-space approximation}
\label{sec:approx-upper}
\label{sec:tents}

Our main approximation result may be considered as a quantitative version of the result of \citet{wang2022unbounded}.
\begin{theorem}[Whole-space approximation by ReLU networks]
\label{thm:relu-approx}
Let $0<s\le1$, $1<p<\infty$, and $L,A>0$. There exists a constant $C$, depending only on $s,d,p,L$, and $A$, such that for each $f\in\mathcal W^{s,p}(\mathbb R^d)\cap\mathcal L^1(\mathbb R^d)$ satisfying $\|f\|_{\mathcal W^{s,p}}\le L$ and $\|f\|_1\le A$, and each $m\ge1$, there exists a ReLU network $g_m:\mathbb R^d\to\mathbb R$ with two hidden layers, of widths at most $2dm$ and $m$, and a linear output, such that
\begin{equation}
 \|g_m-f\|_p\le C m^{-r_p},
 \qquad
 r_p=
 \begin{cases}
 \dfrac{s}{sp'+d},&1<p\le2,\\[1.5ex]
 \dfrac{sp'}{2(sp'+d)},&2<p<\infty.
 \end{cases}
 \label{eq:relu-approx-rate}
\end{equation}
In particular, $\|g_m-f\|_2\le Cm^{-s/(2s+d)}$. The same rate exponent holds in the hidden-unit budget $N=(2d+1)m$, and if $f\ge0$, the output weights may be chosen nonnegative.
\end{theorem}

The network in \cref{thm:relu-approx} has the form
\begin{equation}
 g_m(x)=\sum_{j=1}^m a_j(1-\nu_j\|x-z_j\|_1)_+,
 \qquad a_j\in\mathbb R,\quad \nu_j>0,\quad z_j\in\mathbb R^d.
 \label{eq:relu-intro}
\end{equation}
That is, each tent function uses $2d$ first-layer units for the coordinatewise absolute differences and one second-layer unit for the outer ReLU. The linear combination in \eqref{eq:relu-intro} has $2dm$ first-layer units, $m$ second-layer units and a linear output, for a total of $N=(2d+1)m$ hidden units.

In \eqref{eq:relu-intro}, the positive inverse scales $\nu_j$ may differ, although the approximation construction in \cref{thm:relu-approx} requires only a common scale $\nu_j=\nu$.
A tent function centred at $z\in\mathbb R^d$ with inverse scale $\nu>0$ is positive when $\|x-z\|_1<1/\nu$ and zero otherwise. To see that each tent function has a two-hidden-layer ReLU representation, recall that the ReLU activation is $\sigma(t)=t_+=\max\{t,0\}$ and observe that
\begin{equation}
 (1-\nu\|x-z\|_1)_+
 =\left(1-\sum_{r=1}^d
 \left\{(\nu(x_r-z_r))_++(\nu(z_r-x_r))_+\right\}\right)_+.
 \label{eq:tent-network}
\end{equation}

\begin{definition}[Tent function kernels]
\label{def:kernel}
Let $u:[0,1]\to[0,\infty)$ be a bounded Borel-measurable function with $u(0)=0$ and
\begin{equation}
 c_u=\int_{\mathbb R^d}u\left((1-\|x\|_1)_+\right)\,\mathrm dx\in(0,\infty).
 \label{eq:tau-definition}
\end{equation}
Define $\tau_u(x)=c_u^{-1}u((1-\|x\|_1)_+)$ and $\tau_{u,\nu}(x)=\nu^d\tau_u(\nu x)$ for $\nu>0$. The location-scale family of $\tau_u$ and its $m$-term linear span are, respectively,
\begin{gather*}
 \mathcal P_u=\{\tau_{u,\nu}(\cdot-z):\nu>0,z\in\mathbb R^d\},\\
 \mathrm{span}_m(\mathcal P_u)=
 \left\{\sum_{j=1}^m a_j\tau_{u,\nu_j}(\cdot-z_j):
 a_j\in\mathbb R,\nu_j>0,z_j\in\mathbb R^d\right\}.
\end{gather*}
\end{definition}

For $u(t)=t$, the kernel corresponding to the ReLU tent function is
\[
 \tau_u(x)=\frac{(d+1)!}{2^d}(1-\|x\|_1)_+.
\]

Although the ReLU kernels have the network representation \eqref{eq:tent-network}, a general $u$ satisfying \cref{def:kernel} need not admit a ReLU representation for the second-layer activation. We nevertheless show that when $u$ is continuous and piecewise affine, an $m$-term linear combination admits a ReLU network representation that may use more than $m$ second-layer units.

\begin{proposition}[Kernel linear combinations as two-hidden-layer networks]
\label{prop:tent-networks}
Let $u$ satisfy \cref{def:kernel}, and let $m\ge1$.
\begin{enumerate}[label=(\roman*),leftmargin=2em]
\item Every $g\in\mathrm{span}_m(\mathcal P_u)$ is computed by a two-hidden-layer network with a linear output layer, $2dm$ first-layer ReLU units, and $m$ second-layer units with activation $\rho_u(t)=u(\min\{t_+,1\})$.
\item If $u$ is continuous and piecewise affine with knots $0=t_0<t_1<\cdots<t_{N_{\mathrm{aff}}}=1$, then each kernel $\tau_{u,\nu}(\cdot-z)$ is realised exactly by a two-hidden-layer ReLU network with $2d+N_{\mathrm{aff}}$ hidden units, and every $g\in\mathrm{span}_m(\mathcal P_u)$ by a two-hidden-layer ReLU network with at most $m(2d+N_{\mathrm{aff}})$ hidden units.
\end{enumerate}
\end{proposition}

The proof is given in Appendix~\ref{app:kernel-networks}.

Let $I_{k_{\mathrm{int}}}u$ be the piecewise-affine interpolant on the grid $0,1/k_{\mathrm{int}},\ldots,1$, for positive integers $k_{\mathrm{int}}$. Write $\mathrm{Leb}$ for Lebesgue measure and let $V_d=\mathrm{Leb}\{x\in\mathbb R^d:\|x\|_1\le1\}=2^d/d!$.

The following result provides a bridge between parts (i) and (ii) of \cref{prop:tent-networks} by approximating $u$ with a continuous piecewise-affine function.

\begin{proposition}[Approximation of continuous functions $u$]
\label{prop:continuous-interpolation}
Let $u$ be continuous and satisfy \cref{def:kernel}. Then $\|I_{k_{\mathrm{int}}}u-u\|_{\mathcal L^\infty([0,1])}\to0$ as $k_{\mathrm{int}}\to\infty$. Thus, there exists a positive integer $N_{\mathrm{int}}$, depending only on $u$ and $d$, such that $w=I_{N_{\mathrm{int}}}u$ satisfies
\begin{equation}
 \|w-u\|_{\mathcal L^\infty([0,1])}
 \le\min\left\{\frac{c_u}{2V_d},\|u\|_{\mathcal L^\infty([0,1])}\right\}.
 \label{eq:fixed-interpolation-choice}
\end{equation}
For every such choice, $w$ satisfies \cref{def:kernel}, and \cref{prop:tent-networks}(ii) applies to $w$ with $N_{\mathrm{aff}}=N_{\mathrm{int}}$.
\end{proposition}

The proof is given in Appendix~\ref{app:fixed-profile-interpolation}.

Let $S$ be a subset of a normed space, and write $\operatorname{co}(S)$ for its convex hull, $\overline{\operatorname{co}}(S)$ for its norm closure, and $\operatorname{co}_m(S)$ for the convex combinations of at most $m$ elements of $S$. For each fixed $u$, the upper bound follows from the Maurey--Barron approach to convex approximation \citep{pisier1981remarques,barron1993universal}. We use the following consequence of Corollary~2.6 of \citet{donahue1997rates}.

\begin{lemma}[Convex approximation in $\mathcal L^p$]
\label{lem:donahue-convex}
For $1<p<\infty$, let $S$ be a bounded subset of $\mathcal L^p(\mathbb R^d)$, and suppose $f\in\overline{\operatorname{co}}(S)$. If $K>0$ satisfies $\|f-g\|_p\le K$ for every $g\in S$, then for every $m\ge1$ there exists $h_m\in\operatorname{co}_m(S)$ such that
\[
 \|h_m-f\|_p\le C_pK m^{-\alpha_p},
 \qquad \alpha_p=\min\{1/p',1/2\}.
\]
\end{lemma}

The following upper bound for kernels constructed from ReLU tent functions follows from \cref{lem:donahue-convex}; both proofs are given in Appendix~\ref{app:proofs-approx}.

\begin{corollary}[Upper bound for general tent functions]
\label{thm:approx-main}
Let $0<s\le1$, $1<p<\infty$, $p'=p/(p-1)$, and $L,A>0$, and fix $u$ satisfying \cref{def:kernel}. There exists a constant $C$, depending only on $s,d,p,u,L$, and $A$, such that for every $f\in\mathcal W^{s,p}(\mathbb R^d)\cap\mathcal L^1(\mathbb R^d)$ with $\|f\|_{\mathcal W^{s,p}}\le L$ and $\|f\|_1\le A$, and every $m\ge1$, there exists an approximator $g_m\in\mathrm{span}_{2m}(\mathcal P_u)$, whose components share a common scale, satisfying
\begin{equation}
 \|g_m-f\|_p\le C\,m^{-r_p},
 \label{eq:approx-rate}
\end{equation}
where $r_p$ is given in \eqref{eq:relu-approx-rate}. In particular, $\|g_m-f\|_2\le Cm^{-s/(2s+d)}$, and if $f\ge0$, then $g_m$ may be chosen in $\mathrm{span}_m(\mathcal P_u)$ with nonnegative coefficients summing to $\|f\|_1$.
\end{corollary}

\Cref{thm:relu-approx} is a special case of the more general upper bound in \cref{thm:approx-main}, obtained by taking $u(t)=t$ in \cref{def:kernel} and adjusting the term count as in Appendix~\ref{app:general-approximation}.

\begin{corollary}[Approximation via interpolation]
\label{cor:continuous-approximation}
Let $u$ satisfy the hypotheses of \cref{prop:continuous-interpolation}, and let $N_{\mathrm{int}}$ be such that $w=I_{N_{\mathrm{int}}}u$ satisfies \eqref{eq:fixed-interpolation-choice}. Under the hypotheses of \cref{thm:approx-main}, there exists an approximator $g_m\in\operatorname{span}_{2m}(\mathcal P_w)$, whose components share a common scale, satisfying \eqref{eq:approx-rate}, with the constant $C$ depending on $w$ in place of $u$. Furthermore, $g_m$ has a two-hidden-layer ReLU representation with at most $2m(2d+N_{\mathrm{int}})$ hidden units.
\end{corollary}

Since $N_{\mathrm{int}}$ is fixed independently of $m$, the rate exponent is unchanged when expressed in the number of hidden units. The proof is given in Appendix~\ref{app:general-approximation}.

\subsection{Optimality of the approximation rate}
\label{sec:deterministic-sharpness}

Next, we establish a lower bound when $u$ is a polynomial or a continuous piecewise-affine function.

\begin{theorem}[Whole-space lower bound]
\label{thm:dictionary-lower}
Let $0<s\le1$, $1<p<\infty$, $p'=p/(p-1)$, and $L,A,B>0$. Let $u$ satisfy \cref{def:kernel} and be either a continuous piecewise-affine function with finitely many pieces, or a polynomial function on $[0,1]$. There exists a constant $c>0$, depending only on $s,d,p,u,L,A$, and $B$, such that for every $m\ge1$ there is a nonnegative function
\[
 f_m\in\mathcal W^{s,p}(\mathbb R^d)\cap\mathcal L^1(\mathbb R^d)\cap\mathcal L^\infty(\mathbb R^d),
 \qquad
 \|f_m\|_{\mathcal W^{s,p}}\le L,\quad \|f_m\|_1\le A,\quad \|f_m\|_\infty\le B,
\]
satisfying
\begin{equation}
 \inf_{g\in\mathrm{span}_m(\mathcal P_u)}\|f_m-g\|_p
 \ge c\,m^{-s/(sp'+d)}.
 \label{eq:dictionary-lower}
\end{equation}
\end{theorem}

The proof is given in Appendix~\ref{app:proofs-sharpness}.

Combining \cref{thm:approx-main,thm:dictionary-lower}, we obtain a sharp bound for the case $1<p\le2$ and every $u$ covered by \cref{thm:dictionary-lower}. For the fixed transformation $u$, the lower bound allows arbitrary signed coefficients, centres in $\mathbb R^d$ and positive scales within the location-scale class used by the upper bound. It does not cover ReLU networks beyond this class, and the gap between the upper and lower exponents for $p>2$ remains unresolved. However, in the important case when we take $u(t)=t$, $0<s\le1$, and $L,A,B>0$, and let $\mathcal F$ be the class of nonnegative functions $f\in\mathcal W^{s,2}(\mathbb R^d)\cap\mathcal L^1(\mathbb R^d)\cap\mathcal L^\infty(\mathbb R^d)$ satisfying $\|f\|_{\mathcal W^{s,2}}\le L$, $\|f\|_1\le A$, and $\|f\|_\infty\le B$, \cref{thm:approx-main,thm:dictionary-lower} give, for all $m\ge1$,
\begin{equation}
 c\,m^{-s/(2s+d)}
 \le\sup_{f\in\mathcal F}\ \inf_{g\in\mathrm{span}_m(\mathcal P_u)}\|f-g\|_2
 \le C\,m^{-s/(2s+d)},
 \label{eq:tent-sharpness}
\end{equation}
where $c,C>0$ depend only on $s,d,L,A$, and $B$.

\subsection{Comparison with common compact support}
\label{sec:compact-support}

Next, we restrict all targets to a common compact set $K\subset\mathbb R^d$, fixed independently of $f$ and $m$. Here, $\mathrm{supp}(f)\subseteq K$ means that $f=0$ almost everywhere outside $K$.

\begin{theorem}[Compact-support rate]
\label{thm:compact-dictionary}
Let $0<s\le1$ and $1<p<\infty$. Further, let $u(t)=\sum_{r=1}^{q}a_rt^r$ be a nonnegative polynomial of degree $q\ge1$ satisfying \cref{def:kernel}, and fix a compact set $K\subset\mathbb R^d$. Every $f\in\mathcal W^{s,p}(\mathbb R^d)$ with $\mathrm{supp}(f)\subseteq K$ admits, for each $m\ge1$, an approximator $g_m\in\mathrm{span}_m(\mathcal P_u)$ such that
\begin{equation}
 \|f-g_m\|_p\le C_{K,d,s,p,u}\|f\|_{\mathcal W^{s,p}}m^{-s/d}.
 \label{eq:compact-dictionary}
\end{equation}
\end{theorem}

Although \cref{thm:compact-dictionary} has a familiar form in view of approximation results for shift-invariant spaces \citep{deboor1994approximation,lei1997approximation}, we are not aware of a statement covering the full class of polynomial tent function kernels considered here. We provide a proof in Appendix~\ref{app:proofs-sharpness}.

For ReLU tent functions, the whole-space lower-bound rate in \eqref{eq:tent-sharpness} contrasts with the compact-support upper-bound rate in \cref{thm:compact-dictionary}:
\[
 m^{-s/(2s+d)}\quad\text{on the whole-space class},
 \qquad
 m^{-s/d}\quad\text{under common compact support}.
\]
This comparison demonstrates the cost of working on the whole space.

\section{Least squares regression}
\label{sec:least-squares}

\subsection{A near-minimax estimator}
\label{sec:regression-model}
\label{sec:data-driven}
\label{sec:regression-rates}

We now use the same tent function kernels to estimate an unknown regression function from data. Let $(X_i,Y_i)_{i=1}^n$ be IID observations with $X_i\sim\mu$ and $Y_i=f(X_i)+\xi_i$, where $\mu$ is the covariate probability measure on $\mathbb R^d$.

We assess an estimator $\widehat f$ by its expected squared prediction error
\[
 \mathrm{E}_{f}\|\widehat f-f\|_{\mathcal L^2(\mu)}^2
 =\mathrm{E}_{f}\int_{\mathbb R^d}|\widehat f(x)-f(x)|^2\,\mu(\mathrm dx).
\]
The subscript $f$ above indicates the law defined by the underlying regression function. This loss weights errors by the covariate distribution, and since $\mu$ is a finite measure, we require no $\mathcal L^1(\mathbb R^d)$ bound on the target.

Consider the target class
\begin{equation}
 \begin{gathered}
 f\in\mathcal W^{s,2}(\mathbb R^d)\cap\mathcal L^\infty(\mathbb R^d),
 \qquad 0<s\le1,\\
 \|f\|_{\mathcal W^{s,2}}\le L,\qquad \|f\|_\infty\le B.
 \end{gathered}
 \label{eq:regression-target-bounds}
\end{equation}
For a Lebesgue density $q$ of $\mu$, write $\bar q(R)=\sup_{\|x\|_1>R}q(x)$ for $R\ge1$.

We work under the following regularity assumptions.

\begin{assumption}[Regression model]
\label{ass:regression}
The sample $(X_i,Y_i)_{i=1}^n$ consists of IID observations with $X_i\sim\mu$ and
\[
  Y_i=f(X_i)+\xi_i,
  \qquad \mathrm{E}[\xi_i\mid X_i]=0,
  \qquad \mathrm{E}[\xi_i^2\mid X_i]\le \varsigma^2,
\]
where the conditional moment conditions hold for $\mu$-almost every covariate value.
\end{assumption}

\begin{assumption}[Covariate density]
\label{ass:design}
The distribution $\mu$ has a Lebesgue density $q$ satisfying $0<q(x)\le q_+<\infty$ for all $x\in\mathbb{R}^d$. There exist constants $L_q<\infty$ and $\beta\ge0$ such that, for every radius $R\ge1$,
\[
  |\log q(x)-\log q(t)|
  \le L_q(1+R^\beta)\left\lVert x-t\right\rVert_1
  \qquad
  \text{whenever }\left\lVert x\right\rVert_1\vee \left\lVert t\right\rVert_1\le R .
\]
\end{assumption}

\begin{assumption}[Exponential tails]
\label{ass:tail}
There exist constants $Q_0,b_q,a_q>0$ such that
\[
  \bar q(R)\le Q_0\exp(-b_qR^{a_q}),\qquad R\ge1.
\]
\end{assumption}

The bounded conditional variance in \cref{ass:regression} is standard in nonparametric regression \citep{gyorfi2002distribution,kohler2009unbounded}. Here, \cref{ass:design} controls local density ratios through regularity of the log-density (see, e.g., \citealp[condition~(C1)]{kruijer2010adaptive}). The exponential density bound in \cref{ass:tail} controls the contribution from low-density regions and is of the form used by \citet[condition~(7)]{shen2013adaptive}. These conditions hold for a nondegenerate Gaussian distribution with $\beta=1$ and $a_q=2$, and for a product Laplace distribution with $\beta=0$ and $a_q=1$.

For $u$ satisfying \cref{def:kernel}, we construct the estimator $\widehat f_n^{\rm NW}$ in the sequel. As the construction below shows, the estimator depends only on the observed sample, the dimension $d$, and the chosen function $u$, and thus is adaptive to unknown smoothness and bounds.

\begin{theorem}[Risk of the adaptive estimator]
\label{thm:adaptive-net}
Suppose that \cref{ass:regression,ass:design,ass:tail} hold, fix $u$ satisfying \cref{def:kernel}, and let the regression function satisfy \eqref{eq:regression-target-bounds}. Then $\widehat f_n^{\rm NW}$ satisfies, for every $n\ge2$,
\begin{equation}
 \mathrm{E}_{f}\|\widehat f_n^{\rm NW}-f\|_{\mathcal L^2(\mu)}^2
 \le C n^{-2s/(2s+d)}\{\log(en)\}^{\frac{2sd}{a_q(2s+d)}}.
 \label{eq:adaptive-net-rate}
\end{equation}
The constant $C$ depends only on $s,d,L,B,\varsigma,u$, and the constants in \cref{ass:design,ass:tail}, uniformly in $n\ge2$ and across the target class.
\end{theorem}

We begin with the training observations, from which we construct the local-average candidates. A kernel is centred at each observed covariate, with a common scale across the kernels of each candidate. To select a candidate, we use the calibration observations to estimate pairwise differences in prediction risk.

\paragraph{The local-average candidates.}
Use the first $\lfloor n/2\rfloor$ observations for training and the remaining $n-\lfloor n/2\rfloor$ observations for calibration. At each training covariate $X_i$, we place a kernel. Its value at the prediction input $x$ determines the weight of $Y_i$ in the local average, and thus only observations in the kernel neighbourhood contribute. For $\nu>0$, define the empirical kernel mass and response-weighted linear combination by
\begin{equation}
 \widehat q_{\nu,n}(x)=\frac{1}{\lfloor n/2\rfloor}\sum_{i=1}^{\lfloor n/2\rfloor}\tau_{u,\nu}(x-X_i),
 \qquad
 \widehat r_{\nu,n}(x)=\frac{1}{\lfloor n/2\rfloor}\sum_{i=1}^{\lfloor n/2\rfloor}Y_i\tau_{u,\nu}(x-X_i).
 \label{eq:kernel-sums}
\end{equation}
Dividing the response-weighted sum by the kernel mass provides a weighted average of the responses near $x$, whenever that mass is positive.

Given a floor $\eta>0$, the local average is
\[
 \widehat f^{\rm loc}_{\nu,\eta,n}(x)
 =\frac{\widehat r_{\nu,n}(x)}{\max\{\widehat q_{\nu,n}(x),\eta\}}.
\]
This is an NW-type estimator \citep{nadaraya1964estimating,watson1964smooth}, with the denominator floor used by \citet{kohler2009unbounded} to stabilise local averages where the kernel mass is small.
Let $\Pi_T(t)=\min\{T,\max\{-T,t\}\}$ be the operator that clips $t$ at level $T>0$, and consider the scale grid and tuning parameters
\begin{equation}
 \begin{gathered}
 \mathcal V_n=\left\{2^j:j=0,\ldots,\left\lfloor\frac{\log_2 \lfloor n/2\rfloor}{d}\right\rfloor\right\},
 \qquad N_n=|\mathcal V_n|,\\
 T_n=\lfloor n/2\rfloor^{1/8},\qquad \varepsilon_n=\lfloor n/2\rfloor^{-1/2},\qquad \eta_{\nu,n}=\frac{\nu^d}{\lfloor n/2\rfloor}.
 \end{gathered}
 \label{eq:adaptive-tuning}
\end{equation}
Here, we use clipping to keep the candidate predictions bounded during calibration. The parameter $\nu$ is an inverse spatial scale. The support of the tent function centred at $X_i$ is contained in the ball $\|x-X_i\|_1\le1/\nu$, which gets smaller as $\nu$ increases. Using a kernel with larger $\nu$ reduces the amount of smoothing, but narrows the neighbourhood available for averaging out the noise. Since the smoothness of $f$ is unknown, we construct a candidate at each inverse scale in \eqref{eq:adaptive-tuning} and use the calibration sample to choose among them.
\paragraph{ReLU normalisation.}
To represent the local-average candidates as ReLU networks, we require representations of the kernel linear combinations and an approximation of the clipped ratio. For continuous piecewise-affine $u$, the kernel representation is provided by \cref{prop:tent-networks}, and it remains to approximate $\Pi_T(\widehat f^{\rm loc}_{\nu,\eta,n})$. For $T>0$, $M\ge1$ and $0<\eta\le M$, define
\begin{equation}
 \Phi^T_{\eta,M}(r,z)
 =\Pi_T\left(\frac{\Pi_{TM}(r)}{\max\{z,\eta\}}\right),
 \qquad (r,z)\in\mathbb R\times[0,M].
 \label{eq:clipped-normalizer}
\end{equation}
Observe that the numerator clipping bounds the input to the multiplication network without changing the final clipped ratio, in the sense that
\[
 \Phi^T_{\eta,M}\left(\widehat r_{\nu,n}(x),\widehat q_{\nu,n}(x)\right)
 =\Pi_T\left(\widehat f^{\rm loc}_{\nu,\eta,n}(x)\right)
 \qquad\text{whenever }0\le\widehat q_{\nu,n}(x)\le M.
\]
We have the following ReLU approximation of this map.

\begin{lemma}[A ReLU network for the clipped ratio]
\label{lem:relu-normalizer}
For every clipping level $T>0$, $M\ge1$, $0<\eta\le M$, and $\varepsilon>0$, there exists a ReLU network $\Psi^T_{\eta,M,\varepsilon}:\mathbb R^2\to[-T,T]$ such that
\begin{equation}
 \sup_{r\in\mathbb R,\ 0\le z\le M}
 \left|\Psi^T_{\eta,M,\varepsilon}(r,z)-\Phi^T_{\eta,M}(r,z)\right|\le\varepsilon.
 \label{eq:normalizer-approx}
\end{equation}
The network uses at most $U=U^T_{\eta,M,\varepsilon}=K+3J+2$ hidden units, with $K$ and $J$ defined in Appendix~\ref{app:proofs-network}.
\end{lemma}

For each $\nu\in\mathcal V_n$, set $M_\nu=\max\{1,\|\tau_u\|_\infty\nu^d\}$. Since $0\le\widehat q_{\nu,n}\le M_\nu$ almost everywhere, the map $\Psi^T_{\eta,M,\varepsilon}:\mathbb R^2\to[-T,T]$ from \cref{lem:relu-normalizer} provides the candidate estimator
\begin{equation}
 g_{\nu,n}^{\rm NW}(x)
 =\Psi^{T_n}_{\eta_{\nu,n},M_\nu,\varepsilon_n}
       \left(\widehat r_{\nu,n}(x),\widehat q_{\nu,n}(x)\right),
 \label{eq:relu-normalized-estimator}
\end{equation}
where all tuning parameters are independent of $s$, $L$, $B$ and the design constants.
By \cref{lem:relu-normalizer}, each candidate is bounded by $T_n$ and differs from the clipped local average by at most $\varepsilon_n$ for Lebesgue-almost every $x$. The approximation accuracy in \eqref{eq:adaptive-tuning} is chosen so that this replacement preserves the rate in \cref{thm:adaptive-net}.
We write the candidate list in increasing order of inverse scale as $g_j=g^{\rm NW}_{2^j,n}$, $j=0,\ldots,N_n-1$.

\paragraph{Scale selection.}
For a candidate $g$, let $R(g)=\|g-f\|_{\mathcal L^2(\mu)}^2$ be its risk. Conditionally on the training sample, the candidates are fixed functions, which we can compare using squared-loss differences on the calibration sample to exploit cancellation of the $Y^2$ term and thus avoid assumptions on moments of $Y$ above order two:
\[
 (Y-g(X))^2-(Y-h(X))^2
 =(g(X)-h(X))\{g(X)+h(X)-2Y\}.
\]
The conditional expectation of this difference is $R(g)-R(h)$. We then use median-of-means comparisons to select among these candidates under the second-moment condition in \cref{ass:regression}.

Discard any remainder and divide the retained calibration observations into equal-sized blocks $I_1,\ldots,I_{\widetilde k_n}$, each of size $\ell_n$, according to Appendix~\ref{app:estimator-specification}. For the candidate list $\mathcal G=(g_0,\ldots,g_{N_n-1})$ ordered by increasing inverse scale, we define
\begin{equation}
 \widehat\Delta(g_j,g_l)
 =\operatorname{median}_{1\le b\le\widetilde k_n}
 \left[\frac1{\ell_n}\sum_{i\in I_b}
 \left\{(Y_i-g_j(X_i))^2-(Y_i-g_l(X_i))^2\right\}\right].
 \label{eq:mom-comparison}
\end{equation}
Each block therefore provides an average comparison of the two candidates. Taking the median reduces the influence of blocks with unusually large responses.

A positive $\widehat\Delta(g_j,g_l)$ indicates that $g_j$ appears worse than $g_l$. The maximum over $l$ is the largest estimated disadvantage of $g_j$, including zero from its comparison with itself.
We then select the candidate with the smallest maximum estimated excess risk:
\begin{equation}
 \widehat j=\min\mathop{\rm arg\,min}_{0\le j<N_n}
       \max_{0\le l<N_n}\widehat\Delta(g_j,g_l),
 \qquad \mathcal S_n(\mathcal G)=g_{\widehat j}.
 \label{eq:mom-selector}
\end{equation}
The operation $\mathcal S_n$ is the median-of-means ensemble procedure of \citet{kwon2021mom} applied to the finite scale grid. We can finally define our adaptive estimator by
\begin{equation}
 \widehat f_n^{\rm NW}
 =\mathcal S_n\left((g_{\nu,n}^{\rm NW})_{\nu\in\mathcal V_n}\right).
 \label{eq:selected-network-estimator}
\end{equation}
Observe that the calibration procedure chooses the amount of smoothing from squared-loss comparisons on the calibration sample, without requiring the smoothness $s$ or the bounds $L$ and $B$.
The complete selector specification and the proof of \cref{thm:adaptive-net} are given in Appendix~\ref{app:regression}.

The following minimax bound for the present Sobolev class has the exponent of \citet{stone1982optimal}; see also \citet[Chapter~3]{gyorfi2002distribution}. Its proof follows the classical Assouad scheme \citep[Theorem~2.12]{tsybakov2009nonparametric} and is given in Appendix~\ref{app:proof-lower-bound}.

\begin{theorem}[Minimax lower bound]
\label{thm:lower-main}
Suppose that $q\le q_+<\infty$ on $\mathbb R^d$ and $q\ge q_->0$ on a cube $Q\subset\mathbb R^d$. Consider the model $Y_i=f(X_i)+\xi_i$ with IID errors $\xi_i\sim\mathrm{N}(0,\varsigma^2)$ ($\varsigma>0$) independent of the covariates. For each $0<s\le1$, there exist $L_0,B_0,c>0$ such that, whenever $L\ge L_0$ and $B\ge B_0$,
\[
 \inf_{\bar f_n}\ \sup_{f}
 \mathrm{E}_{f}\|\bar f_n-f\|_{\mathcal L^2(\mu)}^2
 \ge c n^{-2s/(2s+d)}
\]
for all $n\ge1$, where the infimum runs over all measurable estimators and the supremum runs over
\[
 f\in\mathcal W^{s,2}(\mathbb R^d)\cap\mathcal L^\infty(\mathbb R^d),
 \qquad \|f\|_{\mathcal W^{s,2}}\le L,\quad\|f\|_\infty\le B.
\]
\end{theorem}

The Gaussian errors in \cref{thm:lower-main} satisfy \cref{ass:regression}. Furthermore, the globally bounded, pointwise positive design density with locally regular log density in \cref{thm:adaptive-net} has a positive lower bound on a fixed compact cube, and thus also satisfies the design hypotheses of \cref{thm:lower-main}. Together, \cref{thm:adaptive-net,thm:lower-main} establish the minimax polynomial exponent under the design assumptions of \cref{thm:adaptive-net}, whereas the necessity of the logarithmic factor remains unresolved.

\subsection{Density-oracle estimators}
\label{sec:density-oracles}
\label{sec:threshold-adaptive}

We compare inverse-density averaging with the estimator above to examine the guarantees available when the design density is known. Given the design density $q$, inverse-density weighting gives an estimator whose expectation is a convolution with the tent function kernel:
\[
 \mathrm{E}_{f}\left[\frac{Y}{q(X)}\tau_{u,\nu}(x-X)\right]
 =\int_{\mathbb R^d}f(t)\tau_{u,\nu}(x-t)\,\mathrm dt
 =(\tau_{u,\nu}*f)(x).
\]
We consider a density-threshold oracle estimator and a full-density oracle estimator, using the same sample split, scale grid, clipping level and calibration selector as in \cref{sec:data-driven}.

\paragraph{The density-threshold oracle estimator.}
The first estimator uses the design density $q$ and discards observations at which the density falls below $\delta_n$.

For scale $\nu\ge1$ and cutoff $\delta>0$, define
\begin{equation}
 \widetilde f_{\nu,\delta,n}^{\rm thr}(x)
 =\frac{1}{\lfloor n/2\rfloor}\sum_{i=1}^{\lfloor n/2\rfloor}
 \frac{Y_i\mathbf1\{q(X_i)\ge\delta\}}{q(X_i)}
 \tau_{u,\nu}(x-X_i).
 \label{eq:threshold-estimator}
\end{equation}
With $\delta_n=\lfloor n/2\rfloor^{-1}$, the candidate estimators and selected estimator are
\begin{equation}
 g_{\nu,n}^{\rm thr}=\Pi_{T_n}\left(\widetilde f_{\nu,\delta_n,n}^{\rm thr}\right),
 \qquad
 \widehat f_n^{\rm thr}=\mathcal S_n\left((g_{\nu,n}^{\rm thr})_{\nu\in\mathcal V_n}\right).
 \label{eq:adaptive-threshold}
\end{equation}

\begin{theorem}[Rate of the density-threshold oracle estimator]
\label{thm:threshold-upper}
Suppose that \cref{ass:regression,ass:design,ass:tail} hold, fix $u$ satisfying \cref{def:kernel}, and let the regression function satisfy \eqref{eq:regression-target-bounds}. Then, for every $n\ge2$,
\begin{equation}
 \mathrm{E}_{f}\|\widehat f_n^{\rm thr}-f\|_{\mathcal L^2(\mu)}^2
 \le C n^{-2s/(2s+d)}\{\log(en)\}^{\frac{2sd}{a_q(2s+d)}}.
 \label{eq:threshold-rate}
\end{equation}
The constant $C$ depends only on $s,d,L,B,\varsigma,u$, and the constants in \cref{ass:design,ass:tail}, uniformly in $n\ge2$ and across the target class.
\end{theorem}

The density-threshold oracle estimator therefore has the same risk bound as the NW-type estimator. The proof is given in Appendix~\ref{app:proofs-regression}.

Unlike $\widehat f_n^{\rm NW}$, for $\widehat f_n^{\rm thr}$ we need only one weighted linear combination followed by the clipping operation.

\paragraph{The full-density oracle estimator.}
Removing the threshold gives
\begin{equation}
 \begin{split}
 \widetilde f_{\nu,n}^{\rm full}(x)
 &=\frac{1}{\lfloor n/2\rfloor}\sum_{i=1}^{\lfloor n/2\rfloor}\frac{Y_i}{q(X_i)}\tau_{u,\nu}(x-X_i),\\
 g_{\nu,n}^{\rm full}&=\Pi_{T_n}\left(\widetilde f_{\nu,n}^{\rm full}\right),
 \qquad
 \widehat f_n^{\rm full}=\mathcal S_n\left((g_{\nu,n}^{\rm full})_{\nu\in\mathcal V_n}\right).
 \end{split}
 \label{eq:unlocalized-estimator}
\end{equation}
To control its variance over the whole space, define the local density ratio of $q$ at nearby prediction locations $x$ to its value at the training location $t$:
\[
 \chi_\nu(t)=\sup\left\{\frac{q(x)}{q(t)}:
                 \|x-t\|_1\le\nu^{-1}\right\}.
\]
For this estimator, we replace \cref{ass:tail} with the following integrated second-moment condition.

\begin{assumption}[Integrated second moment]
\label{ass:finite-energy}
There exists a constant $S_2<\infty$ such that, uniformly over the regression functions and noise laws in the restricted oracle class,
\[
 \sup_{\nu\ge1}\int_{\mathbb R^d}m_{2,f}(t)\chi_\nu(t)\,\mathrm dt\le S_2,
 \qquad m_{2,f}(t)=\mathrm{E}_f[Y^2\mid X=t].
\]
\end{assumption}

At each training location the neighbourhood is widest at inverse scale one, where the supremum defining the density ratio is largest. \Cref{ass:finite-energy} is therefore equivalent to
\[
 \int_{\mathbb R^d}m_{2,f}(t)\chi_1(t)\,\mathrm dt\le S_2
\]
uniformly over the same class, where the integral is with respect to Lebesgue measure.

Since $m_{2,f}(t)=f(t)^2+\operatorname{Var}_f(Y\mid X=t)$, this condition concerns the target, conditional noise variance and design all at once. In particular, it excludes positive constant conditional noise variance on $\mathbb R^d$, as $\chi_\nu\ge1$.

\begin{theorem}[Logarithm-free rate of the full-density oracle estimator]
\label{thm:finite-energy-upper}
Suppose that \cref{ass:regression,ass:design,ass:finite-energy} hold, fix $u$ satisfying \cref{def:kernel}, and let the regression function satisfy \eqref{eq:regression-target-bounds}. Then, for every $n\ge2$,
\begin{equation}
 \mathrm{E}_{f}\|\widehat f_n^{\rm full}-f\|_{\mathcal L^2(\mu)}^2
 \le Cn^{-2s/(2s+d)}.
 \label{eq:adaptive-unlocalized-rate}
\end{equation}
The constant $C$ depends only on $s,d,L,B,\varsigma,u,S_2$, and the constants in \cref{ass:design}, uniformly in $n\ge2$ and across the target class.
\end{theorem}

The rate in \cref{thm:finite-energy-upper} is minimax over the model class satisfying the integrated second-moment condition; the corresponding lower bound is given in Appendix~\ref{app:full-oracle-lower-bound}.
This logarithm-free rate uses knowledge of $q$ together with the integrated second-moment condition. We do not know whether knowledge of $q$ alone suffices, or whether the logarithm in the NW and density-threshold bounds is necessary.

\subsection{\texorpdfstring{General continuous functions $u$}{General continuous functions u}}
\label{sec:shape-interpolation}

Write $\widehat f_n[w]$ for an estimator rebuilt with the normalised kernel $\tau_w$ in place of $\tau_u$ in all kernel-dependent parts of its construction. Having established the corresponding result for approximation in \cref{cor:continuous-approximation}, we now consider the implications of \cref{prop:continuous-interpolation} for our regression estimators. For a continuous $u$ satisfying \cref{def:kernel}, we can construct ReLU network estimators with the same risk rates by approximating $u$ with a piecewise-affine interpolant.

\begin{theorem}[Continuous $u$ via interpolation]
\label{thm:continuous-realization}
Fix $n\ge2$, and let $u$ be continuous and nonnegative with $u(0)=0$ and $c_u>0$. Choose $N_{\mathrm{int}}$ and $w=I_{N_{\mathrm{int}}}u$ as in \cref{prop:continuous-interpolation}.
Then the estimators $\widehat f_n^{\rm NW}[w]$, $\widehat f_n^{\rm thr}[w]$, and $\widehat f_n^{\rm full}[w]$ are exact ReLU networks and, under the corresponding hypotheses, satisfy the risk bounds of \cref{thm:adaptive-net,thm:threshold-upper,thm:finite-energy-upper}, respectively. Each oracle estimator has at most three hidden layers and uses at most $\lfloor n/2\rfloor(2d+N_{\mathrm{int}})+2$ hidden units, and the NW-type estimator has at most five hidden layers and uses at most
\[
 \lfloor n/2\rfloor(2d+N_{\mathrm{int}})+C_{u,d}\lfloor n/2\rfloor^{13/16}\log(e\lfloor n/2\rfloor)
\]
hidden units.
\end{theorem}

The interpolation tolerance ensures that $c_w\ge c_u/2>0$ and bounds the $\mathcal L^2$ and $\mathcal L^\infty$ norms of the normalised kernel $\tau_w$ by constants depending only on $u$ and $d$. One interpolation level, independent of $n$, therefore suffices for the rebuilt estimators to attain their respective risk bounds.

Appendix~\ref{app:proofs-network} proves the result and gives explicit interpolation computations for H\"older-continuous $u$ in \cref{cor:holder-interpolation}.

\section{Numerical illustration}
\label{sec:numerical}
\label{app:numerical_sanity_check}

We provide a brief illustration of the regression bounds in a one-dimensional Gaussian-design model, comparing the adaptive network estimator with the two density-oracle estimators for the ReLU tent function kernel, with $u(t)=t$.

\subsection{Model}
Let $d=1$, $X\sim\mathrm{N}(0,1)$, and $f(x)=\exp(-x^2)$. We take heteroscedastic Gaussian noise whose conditional standard deviation is proportional to the target:
\[
  Y=f(X)+\xi,
  \qquad
  \xi=\varsigma_\xi f(X)\varepsilon,
  \qquad \varepsilon\sim\mathrm{N}(0,1),
\]
with $\varsigma_\xi=0.25$ and $\varepsilon$ independent of $X$. Then \cref{ass:design,ass:tail} hold with $\beta=1$ and $a_q=2$, and \cref{ass:regression,ass:finite-energy} together with \eqref{eq:regression-target-bounds} hold for each $0<s\le1$ with $B=1$ and a corresponding finite $L$ (see Appendix~\ref{app:numerical-model-check}).

\subsection{Estimators and protocol}
With $u(t)=t$, we have $\tau_{u,\nu}(x-z)=\nu(1-\nu|x-z|)_+$, and all three estimators use the grid and tuning parameters \eqref{eq:adaptive-tuning} (with cutoff $\delta_n=\lfloor n/2\rfloor^{-1}$ for $\widehat f_n^{\rm thr}$) and the median-of-means selector \eqref{eq:mom-selector}. At $100$ logarithmically spaced sample sizes from $n=100$ to $n=100000$, we perform $20$ independent repetitions. In each repetition, we split a single sample of size $n$ into training and calibration sets shared by all three estimators, and evaluate the selected estimators on a common independent test sample of $10000$ standard Gaussian covariates. Expected squared $\mathcal L^2(\mu)$ risks are estimated by averaging squared differences between the predictions and the true function values over the test points and repetitions. Both calibration and evaluation of $\widehat f_n^{\rm NW}$ use the candidates $g_{\nu,n}^{\rm NW}$ in \eqref{eq:relu-normalized-estimator}, each of which uses the ReLU map $\Psi^{T_n}_{\eta_{\nu,n},M_\nu,\varepsilon_n}$ to approximate the clipped local average $\Pi_{T_n}(\widehat f^{\rm loc}_{\nu,\eta_{\nu,n},n})$.

\subsection{Results}

\begin{figure}[t]
 \centering
 \includegraphics[width=0.92\linewidth]{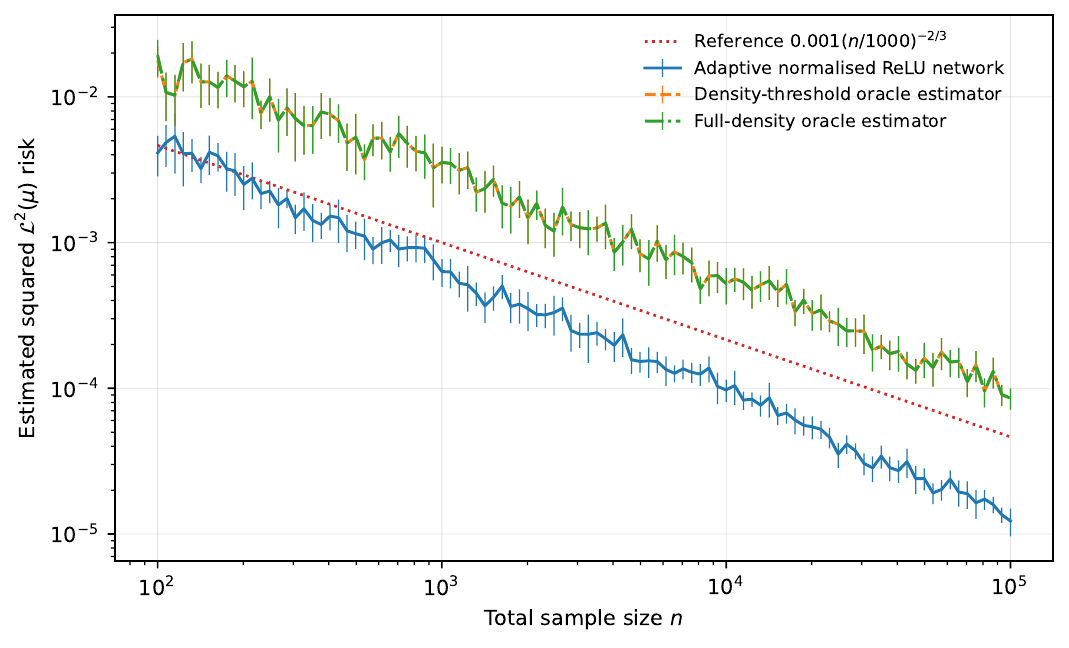}
 \caption{Estimated squared $\mathcal L^2(\mu)$ prediction risk in the one-dimensional Gaussian model of \cref{sec:numerical} for the network estimator $\widehat f_n^{\rm NW}$ (labelled as the adaptive normalised ReLU network) and the two density-oracle estimators $\widehat f_n^{\rm thr}$ (density-threshold) and $\widehat f_n^{\rm full}$ (full-density). Each curve averages $20$ repetitions, error bars span $\pm 1.96$ Monte Carlo standard errors on the original risk scale, and the dotted reference line is proportional to $n^{-2/3}$.}
 \label{fig:finite_energy_sanity_check}
\end{figure}

The median selected inverse scale at $n=100000$ is $\nu=8$ for $\widehat f_n^{\rm NW}$ and $\nu=4$ for each oracle estimator. In \cref{fig:finite_energy_sanity_check}, we observe that the estimated risks of all three estimators decay at least as fast as the reference rate $n^{-2/3}$ given by the polynomial exponent in our risk bounds at $s=1$ (up to the logarithmic factor for $\widehat f_n^{\rm NW}$ and $\widehat f_n^{\rm thr}$). The empirical decay is slightly faster than $n^{-2/3}$, which may be due to the fact that the target $f(x)=\exp(-x^2)$ has smoothness greater than $s=1$. Across all $100$ sample sizes, $\widehat f_n^{\rm NW}$ has the lowest estimated risk. At $n=100000$, its estimated mean risk is $1.23\times10^{-5}$ (Monte Carlo standard error $1.35\times10^{-6}$), when compared to $8.55\times10^{-5}$ (standard error $7.18\times10^{-6}$) for both oracle estimators.

\begin{samepage}
The two density-oracle estimators behave nearly identically here and thus appear as nearly overlapping curves in \cref{fig:finite_energy_sanity_check}. This is likely due to the fact that the inverse-density-weighted responses have negligible conditional second moment in the low-density tails discarded by $\widehat f_n^{\rm thr}$ (see the calculation in Appendix~\ref{app:numerical-model-check}).
\par
\end{samepage}

\begin{samepage}
Local normalisation may further explain the observed risk difference between the NW-type estimator and the density-oracle estimators. While the local average reproduces locally constant parts of $f$ in conditional expectation wherever the denominator floor is inactive, the inverse-density-weighted estimators retain variation from the sampled covariates even in these regions.
\par
\end{samepage}

\FloatBarrier

\section{Conclusions}
\label{sec:discussion}

We sought to quantify whole-space approximation by ReLU networks and to construct network estimators for regression on $\mathbb R^d$. The approximation rate for linear combinations of tent functions is sharp in $\mathcal L^2$ and is slower than the rate under common compact support. For regression, the adaptive local-average network attains the classical polynomial minimax rate with a logarithmic factor, whereas the full-density oracle estimator removes that factor under the integrated second-moment condition. All three selected regression estimators use $O(n)$ hidden units.

Extending the regression results to higher smoothness requires further bias and calibration analysis. The convolution bias bound in Appendix~\ref{app:smooth-extension} applies to the density-oracle estimators for $1<s\le2$, but the NW-type estimator has population smoother $\tau_{u,\nu}*(fq)/(\tau_{u,\nu}*q)$ and requires a separate analysis of its second-order bias. Furthermore, we must improve the calibration remainder $O(n^{-3/4}\log(en))$ when $2s/(2s+d)\ge 3/4$, since $n^{-3/4}\log(en)$ then decays more slowly than $n^{-2s/(2s+d)}$.

For approximation, our lower bound applies to the class of kernel linear combinations. Whether general two-hidden-layer or deeper ReLU networks improve the whole-space rate on the same target class remains open. Although the upper and lower exponents agree for $1<p\le2$, our bounds leave a gap for $p>2$, and we have yet to obtain lower bounds for general measurable functions $u$. For regression, we must also determine whether the logarithm is necessary under bounded conditional variance and our current design assumptions.

Finally, our regression construction places one kernel at each training covariate, which can be memory intensive. It may be possible to obtain smaller networks via sieve estimation or empirical risk minimisation \citep{schmidt2020nonparametric,kohler2021rate,yang2024jmlr,fabozzi2025asymptotic}. Establishing comparable adaptive whole-space risk bounds for such networks would reduce the size of the estimators and would be a valuable future direction.

\section*{Code and numerical data}
Code and numerical data for the illustration in \cref{sec:numerical}, along with instructions for reproducing and checking it, are available from \url{https://github.com/hiendn/Generalized_ReLU_Approximation_and_Regression}.

\section*{AI Use Statement}
OpenAI ChatGPT and Codex were used for exposition, mathematical
formulation, proof checking, proofreading, and formatting.
The authors take responsibility for all parts of this manuscript.

\par\bigskip
\appendix
\renewcommand{\thesection}{\Alph{section}}

\section{Approximation proofs}
\label{app:auxiliary}
\label{app:proofs}

For an open set $U\subset\mathbb R^d$, let $\mathcal C_c^\infty(U)$ denote the infinitely differentiable real-valued functions with compact support in $U$. We also write $\mathbf 1_A$ for the indicator of a set $A$.

\subsection{Sobolev translation}
\begin{lemma}[Sobolev translation bound]
\label{lem:analytic-facts}
If $0<s\le1$, $1<p<\infty$, and $f\in\mathcal{W}^{s,p}(\mathbb{R}^d)$, then
\[
  \left\lVert f(\cdot-y)-f\right\rVert_{\mathcal{L}^p(\mathbb{R}^d)}
  \le C_{s,p,d}\left\lVert y\right\rVert_2^s
  \left\lVert f\right\rVert_{\mathcal{W}^{s,p}(\mathbb{R}^d)},
  \qquad y\in\mathbb{R}^d.
\]
See \citet{leoni2017sobolev,leoni2023fractional}.
\end{lemma}

\subsection{Consequences of the upper bound}
\label{app:general-approximation}

\begin{proof}[Proof of \cref{thm:relu-approx}]
Take $u(t)=t$ in \cref{thm:approx-main}. If $m\ge2$, apply that corollary with $k=\lfloor m/2\rfloor$ and absorb the kernel normalisation and common scale into the coefficients of \eqref{eq:relu-intro}. Since $2k\le m$ and $k\ge m/3$, the resulting error is at most $C m^{-r_p}$ after changing $C$. At $m=1$, the zero approximator has error $\|f\|_p\le L$. For nonnegative targets, the corresponding case of \cref{thm:approx-main} provides $m$ terms directly.
\end{proof}

\begin{proof}[Proof of \cref{cor:continuous-approximation}]
By \cref{prop:continuous-interpolation}, $w$ satisfies \cref{def:kernel}. We apply \cref{thm:approx-main} with $w$ in place of $u$ for the upper bound, and use \cref{prop:tent-networks}(ii) with $N_{\mathrm{aff}}=N_{\mathrm{int}}$ for the stated ReLU representation.
\end{proof}

If $f$ vanishes outside a measurable set of volume at most $V$, H\"older's inequality gives
\[
 \|f\|_1\le V^{1/p'}\|f\|_p\le V^{1/p'}\|f\|_{\mathcal W^{s,p}}.
\]
Consequently, the upper bound holds uniformly over targets with bounded Sobolev norm and support volume, regardless of the location of that support.

\subsection{Proofs for the whole-space upper bound}
\label{app:proofs-approx}
\begin{proof}[Proof of \cref{lem:donahue-convex}]
Corollary~2.6 of \citet{donahue1997rates}, applied in $\mathcal L^p$, provides the rate $m^{-1+1/t}$ with $t=\min\{p,2\}$.
\end{proof}
\Cref{thm:approx-main} follows from a two-term bound at arbitrary scale $\nu$, with explicit dependence on the target norms and function $u$. For $s>0$, we define the kernel moment
\[
 M_s(\tau_u)=\int_{\mathbb R^d}\|z\|_2^s\tau_u(z)\,\mathrm dz,
\]
which satisfies $M_s(\tau_u)\le1$ since $\tau_u$ has unit mass and vanishes outside the unit $\|\cdot\|_1$-ball (where $\|z\|_2\le\|z\|_1\le1$). By a change of variables, we have
\[
 \|\tau_{u,\nu}\|_p=\nu^{d(1-1/p)}\|\tau_u\|_p,
 \qquad
 \int_{\mathbb R^d}\|z\|_2^s\tau_{u,\nu}(z)\,\mathrm dz
 =\nu^{-s}M_s(\tau_u),
\]
for $1\le p<\infty$ and $s>0$. Appendix~\ref{app:proofs-structure} provides explicit constants for particular choices of $u$.

\begin{proposition}[Two-term bound]
\label{prop:approx-oracle}
Let $0<s\le1$, $1<p<\infty$, $p'=p/(p-1)$, and $\alpha_p=\min\{1-1/p,1/2\}$, and fix $u$ satisfying \cref{def:kernel}. For every $f\in\mathcal W^{s,p}(\mathbb R^d)\cap\mathcal L^1(\mathbb R^d)$, every $m\ge1$, and every $\nu>0$, there exists $g_{m,\nu}\in\mathrm{span}_{2m}(\mathcal P_u)$ whose components all have scale $\nu$, such that
\begin{equation}
 \|g_{m,\nu}-f\|_p
 \le C_p\|f\|_1\|\tau_u\|_p\nu^{d/p'}m^{-\alpha_p}
      +C_{s,p,d}\|f\|_{\mathcal W^{s,p}}M_s(\tau_u)\nu^{-s}.
 \label{eq:approx-oracle}
\end{equation}
Choosing $\nu$ to balance the two terms produces a common-scale approximator in $\mathrm{span}_{2m}(\mathcal P_u)$ satisfying
\begin{equation}
 \inf_{g\in\mathrm{span}_{2m}(\mathcal P_u)}\|f-g\|_p
 \le C_{s,d,p}
 (\|f\|_1\|\tau_u\|_p)^{\frac{s}{s+d/p'}}
 (\|f\|_{\mathcal W^{s,p}}M_s(\tau_u))^{\frac{d/p'}{s+d/p'}}
 m^{-\frac{\alpha_p s}{s+d/p'}}.
 \label{eq:approx-shape-rate}
\end{equation}
If $f\ge0$, the approximators may be chosen in $\mathrm{span}_m(\mathcal P_u)$ with nonnegative coefficients summing to $\|f\|_1$.
\end{proposition}

\begin{lemma}[Approximation of the identity]
\label{lem:smoothing}
Fix $0<s\le1$ and $1<p<\infty$, and let $\tau_u$ be as in \cref{def:kernel}. If $f\in\mathcal{W}^{s,p}(\mathbb{R}^d)$ and $\nu>0$, then
\[
  \left\lVert \tau_{u,\nu}*f-f\right\rVert_{\mathcal{L}^p(\mathbb{R}^d)}
  \le C_{s,p,d} M_s(\tau_u)\nu^{-s}\left\lVert f\right\rVert_{\mathcal{W}^{s,p}(\mathbb{R}^d)}.
\]
\end{lemma}

\begin{proof}
Since $\tau_u$ has unit mass, we may write
\[
  \tau_{u,\nu}*f(x)-f(x)=\int_{\mathbb{R}^d}\tau_u(z)\{f(x-z/\nu)-f(x)\}\,\mathrm{d}z.
\]
Applying Minkowski's integral inequality \citep[Appendix~B]{leoni2017sobolev} followed by \cref{lem:analytic-facts} with $y=z/\nu$ gives
\[
\begin{aligned}
  \left\lVert \tau_{u,\nu}*f-f\right\rVert_p
  &\le \int_{\mathbb{R}^d} \tau_u(z)\left\lVert f(\cdot-z/\nu)-f\right\rVert_p\,\mathrm{d}z \\
  &\le C_{s,p,d}\nu^{-s}\left\lVert f\right\rVert_{\mathcal{W}^{s,p}(\mathbb{R}^d)}
  \int_{\mathbb{R}^d}\left\lVert z\right\rVert_2^s\tau_u(z)\,\mathrm{d}z.
\end{aligned}
\]
\end{proof}

\begin{lemma}[Finite-mixture approximation at a fixed scale]
\label{lem:quantization}
Let $1<p<\infty$, $p'=p/(p-1)$, and $\alpha_p=\min\{1-1/p,1/2\}$. Assume that $\tau_u\in\mathcal{L}^p(\mathbb{R}^d)$, and let $f\in\mathcal{L}^1(\mathbb{R}^d)$ be signed. Then, for every $\nu>0$ and $m\ge1$, there exists $g_{m,\nu}\in\mathrm{span}_{2m}(\{\tau_{u,\nu}(\cdot-z):z\in\mathbb{R}^d\})$ such that
\[
  \left\lVert g_{m,\nu}-\tau_{u,\nu}*f\right\rVert_{\mathcal{L}^p(\mathbb{R}^d)}
  \le C_p\left\lVert f\right\rVert_{\mathcal{L}^1(\mathbb{R}^d)}
  \left\lVert \tau_u\right\rVert_{\mathcal{L}^p(\mathbb{R}^d)}
  \nu^{d/p'}m^{-\alpha_p}.
\]
When $f\ge0$, $g_{m,\nu}$ may be chosen with $m$ terms, nonnegative coefficients, and total coefficient mass $\|f\|_1$. When $f$ is signed, the coefficients $a_j$ may be chosen with $\sum_j|a_j|\le\|f\|_1$.
\end{lemma}

\begin{proof}
Consider first $f\ge0$, and put $M=\left\lVert f\right\rVert_1$. If $M=0$, the zero function suffices. When $M>0$, let
\[
  S_\nu=\left\{\tau_{u,\nu}(\cdot-t):t\in\mathbb{R}^d\right\}
  \subset \mathcal L^p(\mathbb{R}^d).
\]
In $\mathcal L^p$, the normalised convolution $M^{-1}\tau_{u,\nu}*f$ is the Bochner integral of $t\mapsto\tau_{u,\nu}(\cdot-t)$ against the probability density $f/M$. Since translation is continuous in $\mathcal L^p$ and every element of $S_\nu$ has norm $\|\tau_{u,\nu}\|_p$, approximating the integral by convex combinations shows that $M^{-1}\tau_{u,\nu}*f\in\overline{\operatorname{co}}(S_\nu)$ with norm at most $\|\tau_{u,\nu}\|_p$. Hence, for every $g\in S_\nu$,
\[
  \left\lVert g-M^{-1}\tau_{u,\nu}*f\right\rVert_p
  \le 2\left\lVert \tau_{u,\nu}\right\rVert_p.
\]
Applying \cref{lem:donahue-convex} yields an $m$-term convex combination $h_m\in\operatorname{co}_m(S_\nu)$ satisfying
\[
  \left\lVert h_m-M^{-1}\tau_{u,\nu}*f\right\rVert_p
  \le C_p\left\lVert \tau_{u,\nu}\right\rVert_p m^{-\alpha_p}.
\]
The coefficients of $Mh_m$ are nonnegative and sum to $M$; scaling the error bound by $M$ and substituting $\left\lVert \tau_{u,\nu}\right\rVert_p=\nu^{d/p'}\left\lVert \tau_u\right\rVert_p$ completes the nonnegative case.

For signed $f$, we write $f=f_+-f_-$ and subtract the $m$-term approximation for $f_-$ from that for $f_+$. The resulting approximation uses at most $2m$ terms, with $\sum_j|a_j|\le\|f_+\|_1+\|f_-\|_1=\|f\|_1$. The error bound follows from the triangle inequality.
\end{proof}

\begin{proof}[Proof of \cref{prop:approx-oracle}]
Take $f\in\mathcal W^{s,p}(\mathbb R^d)\cap\mathcal L^1(\mathbb R^d)$ and $m\ge1$. The zero function suffices when $f=0$, so assume $f\ne0$. The triangle inequality yields \eqref{eq:approx-oracle} by adding the smoothing error in \cref{lem:smoothing} to the error of approximating the convolution by a finite kernel sum in \cref{lem:quantization}.

Both coefficients $a=\|f\|_1\|\tau_u\|_p$ and $b=\|f\|_{\mathcal W^{s,p}}M_s(\tau_u)$ in \eqref{eq:approx-oracle} are positive. Choosing
\[
 \nu=(b/a)^{1/(s+d/p')}m^{\alpha_p/(s+d/p')}
\]
balances the two terms so that each is a constant multiple of
\[
 a^{s/(s+d/p')}b^{(d/p')/(s+d/p')}m^{-\alpha_ps/(s+d/p')},
\]
yielding \eqref{eq:approx-shape-rate}. If $f\ge0$, \cref{lem:quantization} provides $m$ nonnegative weights summing to $\|f\|_1$.
\end{proof}

\begin{proof}[Proof of \cref{thm:approx-main}]
Because the right-hand side of \eqref{eq:approx-shape-rate} is nondecreasing in $\|f\|_1$ and $\|f\|_{\mathcal W^{s,p}}$, we may replace these norms by $A$ and $L$, respectively. For $1<p\le2$, $\alpha_p=1/p'$ gives $\alpha_ps/(s+d/p')=s/(sp'+d)$; for $2\le p<\infty$, $\alpha_p=1/2$ gives $\alpha_ps/(s+d/p')=sp'/\{2(sp'+d)\}$. This yields \eqref{eq:approx-rate} with a constant depending only on $s,d,p,u,L$, and $A$. The nonnegative case follows directly from \cref{prop:approx-oracle}.
\end{proof}

\subsection{\texorpdfstring{Constants for particular choices of $u$}{Constants for particular choices of u}}
\label{app:proofs-structure}

\begin{proposition}[Dependence on $u$]
\label{prop:shape-constants}
For $u$ satisfying \cref{def:kernel}, set $C_d=2^d/(d-1)!$. For $1\le p<\infty$ and $s>0$,
\begin{align}
 c_u&=C_d\int_0^1(1-t)^{d-1}u(t)\,\mathrm dt,\label{eq:shape-mass}\\
 \|\tau_u\|_p&=c_u^{-1}\left\{C_d\int_0^1(1-t)^{d-1}u(t)^p\,\mathrm dt\right\}^{1/p},\label{eq:shape-lp}\\
 \|\tau_u\|_\infty&=c_u^{-1}\|u\|_{\mathcal L^\infty([0,1])},\label{eq:shape-linfty}\\
 M_s(\tau_u)&=\int_{\mathbb R^d}\|z\|_2^s\tau_u(z)\,\mathrm dz
 \le \frac{C_d}{c_u}\int_0^1(1-t)^{d-1+s}u(t)\,\mathrm dt.\label{eq:shape-moment}
\end{align}
\end{proposition}

Applying \eqref{eq:shape-mass} and \eqref{eq:shape-lp} to the power function $u(t)=t^k$, for a positive integer $k$, gives, via the beta integral, $c_u=2^dk!/(d+k)!$ and $\|\tau_u\|_2^2=(d+k)!^2(2k)!/\{2^d(k!)^2(d+2k)!\}$. In particular, for the ReLU tent function ($k=1$), $c_u=2^d/(d+1)!$; when $d=1$, $\tau_u(x)=(1-|x|)_+$, giving $\|\tau_u\|_2^2=2/3$ and $M_s(\tau_u)=2/\{(s+1)(s+2)\}$ for $s>0$.

\begin{proof}[Proof of \cref{prop:shape-constants}]
Since the ball of radius $r$ with respect to the norm $\|\cdot\|_1$ has volume $V_dr^d$ with $V_d=2^d/d!$, radial integration yields, for any nonnegative measurable $F$,
\[
 \int_{\mathbb R^d}F(\|x\|_1)\,\mathrm dx
 =C_d\int_0^\infty F(r)r^{d-1}\,\mathrm dr,
 \qquad C_d=dV_d.
\]
Setting $F(r)=u((1-r)_+)$ and substituting $t=1-r$ on $[0,1]$ yields \eqref{eq:shape-mass}; repeating with $u^p$ and dividing by $c_u^p$ gives \eqref{eq:shape-lp}. Because $(1-t)^{d-1}>0$ on $(0,1)$, the weighted measure and Lebesgue measure share the same null sets on $(0,1)$, yielding \eqref{eq:shape-linfty}. Finally, since $\|x\|_2\le\|x\|_1$,
\[
 M_s(\tau_u)\le\frac{C_d}{c_u}\int_0^1 r^{d-1+s}u(1-r)\,\mathrm dr,
\]
which gives \eqref{eq:shape-moment} upon substituting $t=1-r$.
\end{proof}

\subsection{Deterministic lower bounds and the compact-support comparison}
\label{app:proofs-sharpness}

\subsubsection{Disjoint bumps and the whole-space lower bound}

\begin{lemma}[Sobolev bounds for disjoint bumps]
\label{lem:disjoint-bumps}
Take $1<p<\infty$ and $0<s\le1$. For $v_1,\ldots,v_N\in\mathcal W^{s,p}(\mathbb R^d)$ with pairwise disjoint supports,
\[
 \Big\|\sum_{j=1}^Nv_j\Big\|_p^p=\sum_{j=1}^N\|v_j\|_p^p.
\]
For $0<s<1$,
\[
 \Big[\sum_{j=1}^Nv_j\Big]_{\mathcal W^{s,p}}^p
 \le2^{p-1}\sum_{j=1}^N[v_j]_{\mathcal W^{s,p}}^p.
\]
At $s=1$, the first identity also applies to the $p$th powers of first-derivative norms of smooth bumps. For $h>0$, take $v_j(x)=w\phi_h(x-z_j)$ with $\phi_h(x)=h^{-d}\phi(x/h)$ and $\phi\in\mathcal C_c^\infty(\mathbb R^d)$. Then
\[
 \|v_j\|_p^p=|w|^ph^{-d(p-1)}\|\phi\|_p^p,
 \qquad
 [v_j]_{\mathcal W^{s,p}}^p=|w|^ph^{-d(p-1)-sp}[\phi]_{\mathcal W^{s,p}}^p
\]
when $s<1$; at $s=1$, the second formula takes the same form for the sum of the $p$th powers of the derivative norms.
\end{lemma}

\begin{proof}
The $\mathcal L^p$ identity follows from disjointness of the supports. For each pair $(x,y)$, at most one bump is nonzero at $x$ and at most one at $y$, and thus at most two differences $v_j(x)-v_j(y)$ are nonzero. We therefore have
\[
 \Big|\sum_j(v_j(x)-v_j(y))\Big|^p
 \le2^{p-1}\sum_j|v_j(x)-v_j(y)|^p.
\]
Dividing by $\|x-y\|_2^{d+sp}$ and integrating over $\mathbb R^d\times\mathbb R^d$ proves the seminorm bound, including pairs for which $x$ and $y$ lie in different bump supports. When $s=1$, the derivatives of the smooth bumps also have disjoint supports. The scaling identities follow from the substitutions $x=z_j+h\xi$ and $y=z_j+h\zeta$.
\end{proof}

\begin{proof}[Proof of \cref{thm:dictionary-lower}]
Suppose first that $u$ is continuous and piecewise affine with $N_{\mathrm{aff}}$ pieces. Along any coordinate line, each component $\tau_{u,\nu}(\cdot-z)$ is piecewise affine with at most
\[
 J_u=2N_{\mathrm{aff}}+1
\]
breakpoints, arising at the centre coordinate, up to two boundary points of the ball with respect to the norm $\|\cdot\|_1$, and up to two preimages of each interior knot of $u$. Thus an $m$-term linear combination has at most $J_um$ breakpoints (cancellation can only remove breakpoints).

When $u$ is a polynomial of degree $q$, each coordinate-line slice of a component has at most three breakpoints and degree at most $q$ between them. We set $J_u=3$. The degree bound is therefore $r=1$ for piecewise-affine $u$ and $r=q$ for polynomial $u$.

In either case, along any coordinate line, an $m$-term linear combination restricted to an interval free of breakpoints is a polynomial of degree at most $r$. Fix nonnegative $\psi\in\mathcal C_c^\infty((-1/4,1/4))$ and $\eta\in\mathcal C_c^\infty((-1/4,1/4)^{d-1})$ with $\psi\ne0$ and $\eta\ge\eta_0>0$ on a measurable set $E$ of positive measure. Writing $x'=(x_2,\ldots,x_d)$ for the transverse coordinates, set $\phi(x)=\psi(x_1)\eta(x')$ (when $d=1$, put $\phi=\psi$ and omit $\eta$ and transverse integrations). The polynomials of degree at most $r$ form a closed, finite-dimensional subspace $\Pi_r\subset\mathcal L^p((-1/4,1/4))$. Because $\psi$ is nonzero yet vanishes near the endpoints of $(-1/4,1/4)$, no polynomial agrees almost everywhere with $\psi$, and hence
\[
 e_{p,r,\psi}=\inf_{\pi\in\Pi_r}\int_{-1/4}^{1/4}|\psi(t)-\pi(t)|^p\,\mathrm dt>0.
\]
Set
\[
 N=2J_um+1,\qquad h=N^{-1/(sp'+d)},\qquad
 w=\frac{a_0}{N},\qquad z_j=2je_1,
\]
and define $f_N=w\sum_{j=1}^N\phi_h(\cdot-z_j)$ with $a_0>0$ to be fixed independently of $m$. Since $h\le1$, the bump supports are disjoint, and \cref{lem:disjoint-bumps} gives
\begin{align*}
 \|f_N\|_1&=a_0\|\phi\|_1,\\
 \|f_N\|_p^p&=a_0^pN^{1-p}h^{-d(p-1)}\|\phi\|_p^p
 =a_0^pN^{-sp/(sp'+d)}\|\phi\|_p^p,\\
 [f_N]_{\mathcal W^{s,p}}^p&\le C a_0^pN^{1-p}h^{-d(p-1)-sp}\le Ca_0^p
 \qquad(0<s<1).
\end{align*}
At $s=1$, the same estimate holds for the sum of the $p$th powers of the first-derivative norms, because the powers of $N$ cancel via the identity
\[
 \frac{d(p-1)+sp}{sp'+d}=p-1.
\]
By disjointness, we also have
\[
 \|f_N\|_\infty
 =a_0N^{-1}h^{-d}\|\phi\|_\infty
 =a_0N^{-sp'/(sp'+d)}\|\phi\|_\infty.
\]
Choosing $a_0>0$ sufficiently small ensures that all three norm bounds hold uniformly in $N$.

Now fix any $g\in\mathrm{span}_m(\mathcal P_u)$ and $y'\in E$. On the line $x'=hy'$, consider the $N$ disjoint intervals
\[
 I_j=2j+h(-1/4,1/4).
\]
At most $J_um$ of these intervals contain an interior breakpoint of $g(\cdot,x')$, so on more than $N/2$ intervals the restriction $g(\cdot,x')$ is a polynomial of degree at most $r$. Scaling $I_j$ to $(-1/4,1/4)$ and dividing the polynomial by $wh^{-d}\eta(y')$ preserves membership in $\Pi_r$, whence the definition of $e_{p,r,\psi}$ gives
\[
 \int_{I_j}|f_N(t,hy')-g(t,hy')|^p\,\mathrm dt
 \ge h w^ph^{-dp}\eta(y')^p e_{p,r,\psi}.
\]
Summing over the more than $N/2$ breakpoint-free intervals for each $y'\in E$ and integrating over $x'\in hE$ (using $\eta\ge\eta_0>0$ on $E$ and $\mathrm{Leb}(E)>0$) yields
\[
 \|f_N-g\|_p^p\ge C Nw^ph^{-d(p-1)}.
\]
Substituting $w$ and $h$ and taking $p$th roots gives
\[
 \|f_N-g\|_p
 \ge Ca_0N^{-1/p'}h^{-d/p'}
 =Ca_0N^{-s/(sp'+d)}\ge cm^{-s/(sp'+d)}.
\]
Taking the infimum over $g$ establishes \eqref{eq:dictionary-lower} with $f_m=f_N$.
\end{proof}

\subsubsection{Approximation on a common compact support}

\begin{proof}[Proof of \cref{thm:compact-dictionary}]
Let $\ell$ denote the degree of $u$. By periodising the powers in $u$ and taking a finite difference of kernel dilates, we construct a compactly supported (possibly signed) generator whose integer translates form a partition of unity. We then weight its scaled translates by cell averages of $f$, and thus only cells meeting $\mathrm{supp}(f)$ contribute components.

Let $r\ge1$ and $R\ge d$ be integers, and consider the lattice sum
\[
 P_{r,R}(x)=\sum_{k\in\mathbb Z^d}(R-\|x-k\|_1)_+^r.
\]
For $x\in[0,1)^d$ and $\varepsilon\in\{0,1\}^d$, set
\[
 a_\varepsilon(x)=\sum_{i=1}^d\big\{(1-\varepsilon_i)x_i+\varepsilon_i(1-x_i)\big\}.
\]
Here $\varepsilon\in\{0,1\}^d$ encodes whether each coordinate $k_i$ is written as $-j_i$ or $1+j_i$ with $j_i\ge0$; every $k\in\mathbb Z^d$ has a unique representation of this form, with $\|x-k\|_1=a_\varepsilon(x)+\sum_{i=1}^d j_i$. Counting nonnegative integer vectors $(j_1,\ldots,j_d)$ with $\sum_i j_i=j$ gives
\begin{equation}
 P_{r,R}(x)=\sum_{\varepsilon\in\{0,1\}^d}
 \sum_{j\ge0}\binom{j+d-1}{d-1}(R-a_\varepsilon(x)-j)_+^r.
 \label{eq:periodized-power}
\end{equation}
Fixing $a=a_\varepsilon(x)\in[0,d]$, put $b_a=\lceil a\rceil$, $\theta_a=b_a-a\in[0,1)$, and $N_R=R-b_a\ge0$. The inner sum becomes
\[
 \sum_{j=0}^{N_R}\binom{j+d-1}{d-1}(N_R+\theta_a-j)^r.
\]
Since the binomial coefficient is a polynomial of degree $d-1$ in $j$, expanding $(N_R+\theta_a-j)^r$ and summing powers of $j$ shows that the inner sum is a polynomial in $R$ of degree at most $d+r$. After division by $R^{d+r}$, the inner sum is a Riemann sum on the grid $j/R$. As $R\to\infty$, its upper limit satisfies $N_R/R\to1$, and the sum converges, independently of $a$, to
\[
 \frac{1}{(d-1)!}\int_0^1 t^{d-1}(1-t)^r\,\mathrm dt
 =\frac{r!}{(d+r)!}.
\]
Summing over $\varepsilon\in\{0,1\}^d$, the leading coefficient of $P_{r,R}(x)$ is $2^dr!/(d+r)!$ for every $x$.

Next, we scale $u$ such that each nonzero monomial contributes at the same leading degree after periodisation:
\[
 \chi_{u,R}(x)=R^\ell u\big((1-\|x\|_1/R)_+\big)
 =\sum_{r=1}^\ell a_rR^{\ell-r}(R-\|x\|_1)_+^r.
\]
For integers $R\ge d$, the sum $S_{u,R}(x)=\sum_{k\in\mathbb Z^d}\chi_{u,R}(x-k)$ is a polynomial in $R$ of degree $D=d+\ell$ with leading coefficient
\[
 \sum_{r=1}^\ell a_r\frac{2^dr!}{(d+r)!}
 =\frac{2^d}{(d-1)!}\int_0^1u(t)(1-t)^{d-1}\,\mathrm dt=c_u>0.
\]
Applying the forward difference operator $\Delta_RF(R)=F(R+1)-F(R)$ $D$ times removes all lower-degree ($x$-dependent) terms and leaves $D!$ times the leading coefficient. We define
\begin{equation}
 \Phi_u(x)=\frac{1}{D!c_u}\left.\Delta_R^D\chi_{u,R}(x)\right|_{R=d}
 =\frac{1}{D!c_u}\sum_{i=0}^D(-1)^{D-i}\binom Di\chi_{u,d+i}(x),
 \label{eq:polynomial-partition-generator}
\end{equation}
and bring $\Delta_R^D$ inside the locally finite lattice sum to obtain
\begin{equation}
 \sum_{k\in\mathbb Z^d}\Phi_u(x-k)=1,\qquad x\in\mathbb R^d,
 \label{eq:polynomial-partition}
\end{equation}
first on $[0,1)^d$ and then on all of $\mathbb R^d$ by periodicity. Furthermore, $\Phi_u$ is bounded and supported in the $\|\cdot\|_1$-ball of radius $2d+\ell$. Since $\chi_{u,R}=c_uR^{d+\ell}\tau_{u,1/R}$, $\Phi_u$ is a linear combination of $J=D+1$ kernels from $\mathcal P_u$. By \eqref{eq:polynomial-partition}, the integer translates of $\Phi_u$ reproduce constants, and thus $Q_h$ below lies in the classical framework of approximation from scaled integer translates \citep[Sections~1 and~5]{deboor1994approximation}.

For $0<h\le1$, consider the cubic cells $Q_{h,k}=hk+h[-1/2,1/2)^d$ with cell averages $f_{h,k}=h^{-d}\int_{Q_{h,k}}f(y)\,\mathrm dy$, and define
\[
 Q_hf(x)=\sum_{k\in\mathbb Z^d}f_{h,k}\Phi_u(x/h-k).
\]
By \eqref{eq:polynomial-partition},
\[
 f(x)-Q_hf(x)=\sum_k\Phi_u(x/h-k)\{f(x)-f_{h,k}\}.
\]
Write $A_{h,k}=\{x:\Phi_u(x/h-k)\ne0\}$. The compact support of $\Phi_u$ bounds the number of nonzero terms at each $x$ uniformly in $x$ and $h$, and $|\Phi_u|\le\|\Phi_u\|_\infty$. Bounding $|f(x)-Q_hf(x)|^p$ by a constant multiple of the sum of $p$th powers of the summands and applying Jensen's inequality to each cell average yields
\begin{equation}
 \|f-Q_hf\|_p^p
 \le C h^{-d}\sum_k\int_{A_{h,k}}\int_{Q_{h,k}}|f(x)-f(y)|^p\,\mathrm dy\,\mathrm dx.
 \label{eq:local-average-error}
\end{equation}
Whenever $x\in A_{h,k}$ and $y\in Q_{h,k}$, we have $\|x-y\|_2\le C_uh$, so $h^{-d}\le C h^{sp}\|x-y\|_2^{-d-sp}$ across the domain of integration. Since the cells $Q_{h,k}$ are disjoint in $y$, for $0<s<1$ we obtain
\[
 \|f-Q_hf\|_p^p
 \le Ch^{sp}\int_{\mathbb R^d}\int_{\mathbb R^d}
 \frac{|f(x)-f(y)|^p}{\|x-y\|_2^{d+sp}}\,\mathrm dy\,\mathrm dx.
\]

For $s=1$, we instead apply Poincar\'e's inequality on enlarged cubes $D_{h,k}$ of side $C_uh$ centred at $hk$ containing both $Q_{h,k}$ and $A_{h,k}$; each point lies in at most $(\lceil C_u\rceil+1)^d$ cubes uniformly in $h$. Letting $f_D$ denote the mean of $f$ over $D_{h,k}$, Jensen's inequality gives $|f_{h,k}-f_D|^p\le h^{-d}\int_{Q_{h,k}}|f(y)-f_D|^p\,\mathrm dy$. Splitting $f-f_{h,k}=(f-f_D)+(f_D-f_{h,k})$ and applying Poincar\'e's inequality on $D_{h,k}$ yields
\[
 \int_{A_{h,k}}|f(x)-f_{h,k}|^p\,\mathrm dx
 \le C\int_{D_{h,k}}|f(x)-f_D|^p\,\mathrm dx
 \le Ch^p\int_{D_{h,k}}\sum_{i=1}^d|\partial_i f(x)|^p\,\mathrm dx.
\]
Bounded overlap of the cubes $D_{h,k}$ gives $\|f-Q_hf\|_p\le Ch\|f\|_{\mathcal W^{1,p}}$. Thus, for all $0<s\le1$,
\[
 \|f-Q_hf\|_p\le Ch^s\|f\|_{\mathcal W^{s,p}}.
\]

Finally, we select $h$ such that $Q_hf\in\mathrm{span}_m(\mathcal P_u)$. When $\mathrm{supp}(f)\subseteq K$, at most $C_Kh^{-d}$ cells intersect $K$ and can have nonzero averages. Because $\tau_{u,\nu}(x/h-k)=h^d\tau_{u,\nu/h}(x-hk)$, each shifted dilate of $\Phi_u$ uses $J$ atoms from $\mathcal P_u$, so $Q_hf$ uses at most $C_KJh^{-d}$ terms. For $m\ge C_KJ$, taking $h=(C_KJ/m)^{1/d}$ uses at most $m$ terms and gives error $O(h^s)=O(m^{-s/d})$. For $m<C_KJ$, setting $g_m=0$ and enlarging $C_{K,d,s,p,u}$ completes the proof.
\end{proof}

\section{Regression proofs and estimator specification}
\label{app:regression}

\subsection{Complete specification of the calibration selector}
\label{app:estimator-specification}

For $n\ge2$, let $N_n=|\mathcal V_n|$, with $\mathcal V_n$ as in \eqref{eq:adaptive-tuning}. The nominal and realised numbers of calibration blocks are
\begin{equation}
 k_n=\min\left\{k\in\{1,3,5,\ldots\}:k\ge8\log\left(2N_n^2n^3\right)\right\},
 \label{eq:validation-blocks}
\end{equation}
\begin{equation}
 \widetilde k_n=\min\left\{k_n,\,2\left\lfloor\frac{(n-\lfloor n/2\rfloor)-1}{2}\right\rfloor+1\right\},
 \qquad \ell_n=\left\lfloor\frac{(n-\lfloor n/2\rfloor)}{\widetilde k_n}\right\rfloor.
 \label{eq:calibration-block-count}
\end{equation}
Beginning at sample index $\lfloor n/2\rfloor+1$, partition the first $\widetilde k_n\ell_n$ calibration observations into consecutive blocks $I_1,\ldots,I_{\widetilde k_n}$ of size $\ell_n$ and discard the remainder. Each block is nonempty, and $\widetilde k_n$ is odd. The median in \eqref{eq:mom-comparison} is the order statistic $z_{((\widetilde k_n+1)/2)}$ of the block averages $z_1,\ldots,z_{\widetilde k_n}$.

Candidates are ordered by increasing inverse scale, and thus the minimum-index convention in \eqref{eq:mom-selector} breaks ties in favour of the tied candidate with the widest kernel. We return the selected estimator without refitting. For $n=1$, set $\widehat f_1(x)=\Pi_1(Y_1)$ for each of the three procedures.
When $n\ge2$, the grid $\mathcal V_n$ contains a scale within a factor of two of every scale in $[1,\lfloor n/2\rfloor^{1/d}]$. By \cref{lem:relu-normalizer} and the clipped-ratio identity following \eqref{eq:clipped-normalizer}, the candidates satisfy
\[
 \left|g_{\nu,n}^{\rm NW}(x)
 -\Pi_{T_n}\left(\widehat f^{\rm loc}_{\nu,\eta_{\nu,n},n}(x)\right)\right|
 \le\varepsilon_n
\]
for almost every $x\in\mathbb R^d$.
Since $\nu\le \lfloor n/2\rfloor^{1/d}$ on $\mathcal V_n$, the denominator floor satisfies $0<\eta_{\nu,n}\le1$. Each observation contributes at most $\|\tau_u\|_\infty\nu^d/\lfloor n/2\rfloor=\|\tau_u\|_\infty\eta_{\nu,n}$ to $\widehat q_{\nu,n}$, and thus the floor and sampling terms in \cref{prop:relu-normalized-risk} have the same order. When $\lfloor n/2\rfloor\ge B^8$, $T_n\ge B$ and clipping cannot increase the distance to $f$; for the remaining sample sizes, we use $|g_{\nu,n}^{\rm NW}|\le T_n$. The uniform ratio approximation contributes at most a constant times $\varepsilon_n^2=\lfloor n/2\rfloor^{-1}$ to squared risk. Finally, $N_n=O(\log(e\lfloor n/2\rfloor))$ and $k_n=O(\log(en))$ yield the calibration remainder $O(n^{-3/4}\log(en))$ in \cref{lem:adaptive-selection}.

\subsection{Proofs for regression upper bounds}
\label{app:proofs-regression}

After proving a conditional calibration inequality for the median-of-means selector \eqref{eq:mom-selector}, we establish bounds on the volumes of density level sets and identify a balancing comparison scale in the dyadic grid $\mathcal V_n$ under the exponential tail envelope. We then derive fixed-scale risk bounds for the density-threshold oracle estimator, the local-average network candidates, and the full-density oracle estimator, combining each with the calibration inequality to prove Theorems~\ref{thm:threshold-upper}, \ref{thm:adaptive-net} and \ref{thm:finite-energy-upper}, respectively.

\subsubsection{Calibration inequality}

\begin{lemma}[Risk bound for the calibration selector]
\label{lem:adaptive-selection}
Suppose that \cref{ass:regression} holds and that $\|f\|_{\mathcal L^\infty(\mu)}\le B<\infty$. Write $\mathcal D_n=((X_i,Y_i))_{i=1}^{\lfloor n/2\rfloor}$ for the training data, and let $\mathcal G=(g_j)_{j=0}^{N_n-1}$ be a jointly measurable list of candidates formed from $\mathcal D_n$ with $|g_j(x)|\le T_n$ for each $j$. Set $p_n=\min\{1,N_n^2\exp(-\widetilde k_n/8)\}$. Then, for $n\ge2$,
\begin{equation}
 \begin{split}
 \mathbb E\left[\|\mathcal S_n(\mathcal G)-f\|_{\mathcal L^2(\mu)}^2\mid\mathcal D_n\right]
 \le{}&\frac73\min_{0\le j<N_n}\|g_j-f\|_{\mathcal L^2(\mu)}^2\\
 &+C\left\{(T_n+B)^2+\varsigma^2\right\}\frac{\widetilde k_n}{(n-\lfloor n/2\rfloor)}
 +(T_n+B)^2p_n,
 \end{split}
 \label{eq:selection-oracle}
\end{equation}
where $C$ is a universal constant. Conditionally on $\mathcal D_n$, the probability that \eqref{eq:uniform-comparison-event} fails for at least one candidate pair is at most $p_n$, and on the failure event the squared prediction error is at most $(T_n+B)^2$. Whenever $(n-\lfloor n/2\rfloor)\ge k_n$, we have $\widetilde k_n=k_n$ and $p_n\le n^{-3}$.
\end{lemma}

\begin{proof}[Proof of \cref{lem:adaptive-selection}]
Conditionally on $\mathcal D_n$, the candidates are fixed functions and the calibration observations remain IID from the regression model. For $g,h\in\mathcal G$, write the squared-loss difference as
\[
 Z_{g,h}=(Y-g(X))^2-(Y-h(X))^2
        =(g(X)-h(X))\{g(X)+h(X)-2Y\}.
\]
Then $\mathbb EZ_{g,h}=\|g-f\|_{\mathcal L^2(\mu)}^2-\|h-f\|_{\mathcal L^2(\mu)}^2$. Setting $D_n=(T_n+B)^2+\varsigma^2$, we have
\[
 \mathbb E[\{g(X)+h(X)-2Y\}^2\mid X]
 =\{g(X)+h(X)-2f(X)\}^2+4\operatorname{Var}(Y\mid X)
 \le4D_n,
\]
and multiplying by $\{g(X)-h(X)\}^2$ and taking expectations gives
\begin{equation}
 \operatorname{Var}(Z_{g,h})\le \mathbb EZ_{g,h}^2
 \le4D_n\|g-h\|_{\mathcal L^2(\mu)}^2.
 \label{eq:loss-difference-variance}
\end{equation}
Let $V_{g,h}=\operatorname{Var}(Z_{g,h})$. Following \citet[Section~2.1]{lugosi2019survey}, call a block bad for $(g,h)$ if its average of $Z_{g,h}$ differs from $\mathbb EZ_{g,h}$ by more than $\sqrt{8V_{g,h}\widetilde k_n/(n-\lfloor n/2\rfloor)}$. When $V_{g,h}>0$, Chebyshev's inequality and $\ell_n\ge (n-\lfloor n/2\rfloor)/(2\widetilde k_n)$ bound the probability of a bad block by $1/4$; when $V_{g,h}=0$, the block average equals its mean almost surely. Conditionally on $\mathcal D_n$, the bad-block indicators are independent, each with probability at most $1/4$. Applying the exponential Markov inequality with exponent $\log 3$ yields
\[
 \mathbb P\left\{\text{at least }\widetilde k_n/2\text{ blocks are bad}\mid\mathcal D_n\right\}
 \le(\sqrt3/2)^{\widetilde k_n}\le e^{-\widetilde k_n/8}.
\]
The median lies within the tolerance whenever strictly fewer than $\widetilde k_n/2$ blocks are bad. A union bound over at most $N_n^2$ ordered pairs gives an event of conditional probability at least $1-p_n$ on which, simultaneously for all $g,h\in\mathcal G$,
\begin{equation}
 \begin{aligned}
 &\left|\widehat\Delta(g,h)-\{\|g-f\|_{\mathcal L^2(\mu)}^2-\|h-f\|_{\mathcal L^2(\mu)}^2\}\right|\\
 &\quad\le\sqrt{32D_n\widetilde k_n/(n-\lfloor n/2\rfloor)}\,\|g-h\|_{\mathcal L^2(\mu)}\\
 &\quad\le\frac14\{\|g-f\|_{\mathcal L^2(\mu)}^2+\|h-f\|_{\mathcal L^2(\mu)}^2\}+r_n,
 \end{aligned}
 \label{eq:uniform-comparison-event}
\end{equation}
where $r_n=64D_n\widetilde k_n/(n-\lfloor n/2\rfloor)$; the second inequality uses $\|g-h\|_{\mathcal L^2(\mu)}^2\le2\|g-f\|_{\mathcal L^2(\mu)}^2+2\|h-f\|_{\mathcal L^2(\mu)}^2$ together with $8\sqrt{ab}\le a/4+64b$.

Let $g_*\in\mathcal G$ minimise $\|g-f\|_{\mathcal L^2(\mu)}^2$, and set $\widehat g=\mathcal S_n(\mathcal G)$. On the event \eqref{eq:uniform-comparison-event}, applying the bound at $g=g_*$ (using $\|h-f\|_{\mathcal L^2(\mu)}^2\ge\|g_*-f\|_{\mathcal L^2(\mu)}^2$) and at $(g,h)=(\widehat g,g_*)$ provides
\begin{align*}
 \max_h\widehat\Delta(g_*,h)&\le\frac12\|g_*-f\|_{\mathcal L^2(\mu)}^2+r_n,\\
 \max_h\widehat\Delta(\widehat g,h)
 &\ge\frac34\|\widehat g-f\|_{\mathcal L^2(\mu)}^2-\frac54\|g_*-f\|_{\mathcal L^2(\mu)}^2-r_n.
\end{align*}
Since $\max_h\widehat\Delta(\widehat g,h)\le\max_h\widehat\Delta(g_*,h)$, rearranging yields
\[
 \|\widehat g-f\|_{\mathcal L^2(\mu)}^2\le\frac73\|g_*-f\|_{\mathcal L^2(\mu)}^2+\frac83r_n.
\]
Off the event \eqref{eq:uniform-comparison-event}, $\|\widehat g-f\|_{\mathcal L^2(\mu)}^2\le(T_n+B)^2$, so taking conditional expectations proves \eqref{eq:selection-oracle}. Whenever $(n-\lfloor n/2\rfloor)\ge k_n$, we have $\widetilde k_n=k_n$ and \eqref{eq:validation-blocks} implies $N_n^2e^{-k_n/8}\le(2n^3)^{-1}\le n^{-3}$. The block averages and medians in \eqref{eq:mom-comparison} are measurable in the data, as is the index selected by \eqref{eq:mom-selector}. Since each candidate is jointly measurable, the selected estimator is jointly measurable in the data and prediction input.
\end{proof}

\subsubsection{Density level sets and a comparison scale}

For each $\lambda>0$, define a radius $R_\lambda$, a volume factor $\Lambda(\lambda)$, and a local density-ratio factor $\Gamma_{\nu,\lambda}$ by
\begin{equation}
  R_\lambda=2+\left(b_q^{-1}\log\left(e+\frac{Q_0}{\lambda}\right)\right)^{1/a_q},
  \qquad
  \Lambda(\lambda)=1+\left(\log\left(e+\frac{Q_0}{\lambda}\right)\right)^{d/a_q},
  \label{eq:tail-radius-lambda}
\end{equation}
and
\begin{equation}
  \Gamma_{\nu,\lambda}
  =\exp\left(\frac{L_q\left(1+(R_\lambda+1)^\beta\right)}{\nu}\right),
  \qquad \nu\ge1.
  \label{eq:localized-gamma}
\end{equation}
By \cref{ass:design}, $\Gamma_{\nu,\lambda}$ bounds $q(x)/q(t)$ whenever $\|x\|_1\vee\|t\|_1\le R_\lambda+1$ and $\|x-t\|_1\le\nu^{-1}$. Since $\nu^{-1}\le1$, every kernel neighbourhood centred within radius $R_\lambda$ lies inside radius $R_\lambda+1$.

\begin{lemma}[Level-set and tail bounds from the design envelope]
\label{lem:tail-level-sets}
Under \cref{ass:tail}, let $R_\lambda$ and $\Lambda(\lambda)$ be given by \eqref{eq:tail-radius-lambda} for $0<\lambda<\infty$. There exists a constant $C$, depending only on $d,Q_0,b_q$, and $a_q$, such that
\begin{align*}
  \{x:q(x)\ge\lambda\}&\subseteq\{x:\left\lVert x\right\rVert_1\le R_\lambda\},\\
  \mathrm{Leb}\{x:q(x)\ge\lambda\}&\le C\Lambda(\lambda),\\
  \mu\{x:\left\lVert x\right\rVert_1>R_\lambda\}&\le C\lambda\Lambda(\lambda),\\
  \sup_{\left\lVert x\right\rVert_1>R_\lambda-1}q(x)&\le C\lambda.
\end{align*}
The same constant also gives $\mathrm{Leb}\{x:\left\lVert x\right\rVert_1\le R_\lambda+1\}\le C\Lambda(\lambda)$.
\end{lemma}

\begin{proof}
Write $S_\lambda=\left(b_q^{-1}\log\left(e+Q_0/\lambda\right)\right)^{1/a_q}$, so $R_\lambda=2+S_\lambda$. If $\left\lVert x\right\rVert_1>R_\lambda$, then \cref{ass:tail} gives
\[
  q(x)\le Q_0\exp(-b_qR_\lambda^{a_q})
  \le Q_0\exp(-b_qS_\lambda^{a_q})
  =\frac{Q_0}{e+Q_0/\lambda}
  < \lambda.
\]
Repeating with $R_\lambda-1=1+S_\lambda$ gives $\sup_{\left\lVert x\right\rVert_1>R_\lambda-1}q(x)\le\lambda$.

Because $R_\lambda+1\le C\left(1+\log(e+Q_0/\lambda)^{1/a_q}\right)$, the volume formula for $\|\cdot\|_1$-balls yields
\[
  \mathrm{Leb}\{x:\left\lVert x\right\rVert_1\le R_\lambda+1\}
  \le C\left(1+\log(e+Q_0/\lambda)^{d/a_q}\right)
  =C\Lambda(\lambda),
\]
which also bounds $\mathrm{Leb}\{x:q(x)\ge\lambda\}$ by the inclusion proved above.

For the tail probability, letting the radius increase to $\|x\|_1>1$ in \cref{ass:tail} gives $q(x)\le Q_0e^{-b_q\|x\|_1^{a_q}}$, and integrating radially with respect to the norm $\|\cdot\|_1$ yields
\[
 \mu\{x:\|x\|_1>R_\lambda\}
 \le C_dQ_0\int_{R_\lambda}^\infty r^{d-1}e^{-b_qr^{a_q}}\,\mathrm dr.
\]
Substituting $y=b_qr^{a_q}$ bounds the integral by
\[
  C\int_{b_qR_\lambda^{a_q}}^\infty y^{d/a_q-1}e^{-y}\,\mathrm{d}y
  \le C\left(1+R_\lambda^d\right)e^{-b_qR_\lambda^{a_q}}
  \le C\lambda\Lambda(\lambda),
\]
where the middle inequality follows by writing $y=z+t$ with $z=b_qR_\lambda^{a_q}\ge b_q2^{a_q}$ and using $(z+t)^{d/a_q-1}\le C(1+z^{d/a_q})(1+t^{d/a_q})$ for $t\ge0$, and the last follows from the definitions of $R_\lambda$ and $\Lambda(\lambda)$.
\end{proof}

\begin{lemma}[A comparison scale in the grid]
\label{lem:adaptive-grid}
Fix $0<s\le1$ and the constants in \cref{ass:design,ass:tail}, and put $H_n=1+\{\log(e\lfloor n/2\rfloor)\}^{d/a_q}$. Then, for all sufficiently large $n$, there exists $\nu_n\in\mathcal V_n$ such that
\begin{gather}
 \tfrac12(\lfloor n/2\rfloor/H_n)^{1/(2s+d)}\le\nu_n\le(\lfloor n/2\rfloor/H_n)^{1/(2s+d)},
 \label{eq:comparison-scale}\\
 \Gamma_{\nu_n,\lfloor n/2\rfloor^{-1}}+\Gamma_{\nu_n,\eta_{\nu_n,n}}\le C,
 \qquad
 \Lambda(\lfloor n/2\rfloor^{-1})+\Lambda(\eta_{\nu_n,n})\le CH_n,
 \label{eq:comparison-density}\\
 \nu_n^{-2s}+\frac{\nu_n^dH_n}{\lfloor n/2\rfloor}+\lfloor n/2\rfloor^{-1}
 \le C(H_n/\lfloor n/2\rfloor)^{2s/(2s+d)}.
 \label{eq:comparison-balance}
\end{gather}
\end{lemma}

\begin{proof}
Note first that $(\lfloor n/2\rfloor/H_n)^{1/(2s+d)}$ tends to infinity and never exceeds $\lfloor n/2\rfloor^{1/d}$; rounding it down to a power of $2$ produces $\nu_n\in\mathcal V_n$ satisfying \eqref{eq:comparison-scale}. Since $\lfloor n/2\rfloor^{-1}\le\eta_{\nu_n,n}\le1$, the logarithms in \eqref{eq:tail-radius-lambda} are $O(\log(e\lfloor n/2\rfloor))$ at both $\lambda=\lfloor n/2\rfloor^{-1}$ and $\lambda=\eta_{\nu_n,n}$, yielding the second bound in \eqref{eq:comparison-density}. By \eqref{eq:tail-radius-lambda} and \eqref{eq:comparison-scale}, the exponents in both $\Gamma$ factors are bounded by
\[
 C\frac{1+\{\log(e\lfloor n/2\rfloor)\}^{\beta/a_q}}{(\lfloor n/2\rfloor/H_n)^{1/(2s+d)}},
\]
which tends to zero as $n\to\infty$ because the positive power of $\lfloor n/2\rfloor$ dominates the logarithmic factors; hence both density-ratio factors remain uniformly bounded. Finally, \eqref{eq:comparison-scale} bounds the first two terms of \eqref{eq:comparison-balance} by $C(H_n/\lfloor n/2\rfloor)^{2s/(2s+d)}$, which also dominates $\lfloor n/2\rfloor^{-1}$ since $2s/(2s+d)<1$ and $H_n\ge1$.
\end{proof}

\subsubsection{Density-threshold candidates}

\begin{theorem}[Fixed-scale density-threshold bound]
\label{thm:threshold-risk}
Suppose that \cref{ass:regression,ass:design,ass:tail} hold, fix $u$ satisfying \cref{def:kernel}, and impose \eqref{eq:regression-target-bounds}. For any $n\ge2$, $\nu\ge1$, and $\delta>0$,
\begin{equation}
 \begin{split}
 \mathbb E_{f}\|\widetilde f_{\nu,\delta,n}^{\rm thr}-f\|_{\mathcal L^2(\mu)}^2
 \le C_0\bigg\{&L^2M_s(\tau_u)^2\nu^{-2s}+L^2\Gamma_{\nu,\delta}\delta\\
 &+(B^2+\varsigma^2)\Gamma_{\nu,\delta}\|\tau_u\|_2^2
          \frac{\nu^d}{\lfloor n/2\rfloor}\Lambda(\delta)\bigg\},
 \end{split}
 \label{eq:threshold-oracle}
\end{equation}
where $C_0$ depends only on $s,d,q_+,L_q,\beta,Q_0,b_q$, and $a_q$. Clipping at any $T\ge B$ preserves the bound.
\end{theorem}

\begin{proof}[Proof of \cref{thm:threshold-risk}]
If $\delta>q_+$, then $\widetilde f_{\nu,\delta,n}^{\rm thr}=0$ with risk at most $q_+\|f\|_2^2\le\delta L^2$, which is absorbed by the second term in \eqref{eq:threshold-oracle} since $\Gamma_{\nu,\delta}\ge1$. Assume now $0<\delta\le q_+$, and abbreviate $K_\nu=\tau_{u,\nu}$ and $m_2(t)=\mathbb E_{f}[Y^2\mid X=t]$. Taking expectations cancels $1/q(X_i)$ against the design density:
\[
  b_{\nu,\delta}(x)=\mathbb E\widetilde f_{\nu,\delta,n}^{\rm thr}(x)
  =K_\nu*(f\mathbf 1_{\{q\ge\delta\}})(x).
\]
On $\{q\ge\delta\}$, the weight $1/q$ is at most $\delta^{-1}$, while $K_\nu$ and $m_2$ are bounded, so $\widetilde f_{\nu,\delta,n}^{\rm thr}$ has finite expected squared $\mathcal L^2(\mu)$ norm. By Fubini's theorem,
\[
  \mathbb{E}_{f}\left\lVert \widetilde f_{\nu,\delta,n}^{\rm thr}-f\right\rVert_{\mathcal L^2(\mu)}^2
  \le \left\lVert b_{\nu,\delta}-f\right\rVert_{\mathcal L^2(\mu)}^2
  +\mathbb E_{f}\left\lVert \widetilde f_{\nu,\delta,n}^{\rm thr}-b_{\nu,\delta}\right\rVert_{\mathcal L^2(\mu)}^2.
\]

Decompose the bias as $b_{\nu,\delta}-f=(K_\nu*f-f)-K_\nu*(f\mathbf 1_{\{q<\delta\}})$. Since $q\le q_+$, \cref{lem:smoothing} gives $\|K_\nu*f-f\|_{\mathcal L^2(\mu)}^2\le q_+\|K_\nu*f-f\|_2^2\le C_{s,d}q_+L^2M_s(\tau_u)^2\nu^{-2s}$. For the discarded part, Jensen's inequality with the unit-mass kernel $K_\nu$ and Fubini's theorem yield
\[
  \left\lVert K_\nu*(f\mathbf 1_{\{q<\delta\}})\right\rVert_{\mathcal L^2(\mu)}^2
  \le \int_{\{q(t)<\delta\}} f(t)^2
       \int_{\mathbb R^d} q(x)K_\nu(x-t)\,\mathrm d x\,\mathrm d t.
\]
We split the outer integral at $\|t\|_1=R_\delta$. For $\|t\|_1\le R_\delta$, $K_\nu(x-t)>0$ implies $\|x\|_1\le R_\delta+1$ and hence $q(x)\le\Gamma_{\nu,\delta}q(t)$ by \eqref{eq:localized-gamma}, bounding this part by
\[
  \Gamma_{\nu,\delta}\int_{\{q(t)<\delta\}} f(t)^2q(t)\,\mathrm d t
  \le L^2 \Gamma_{\nu,\delta}\delta.
\]
For $\|t\|_1>R_\delta$, $K_\nu(x-t)>0$ implies $\|x\|_1>R_\delta-1$, so \cref{lem:tail-level-sets} gives $q(x)\le C\delta$ and $\|f\|_2^2\le L^2$ bounds this part by $CL^2\delta$. Together, the low-density bias contribution is at most $CL^2\Gamma_{\nu,\delta}\delta$.

For the variance, independence of the $\lfloor n/2\rfloor$ summands gives
\[
  \mathbb E_{f}\left\lVert \widetilde f_{\nu,\delta,n}^{\rm thr}-b_{\nu,\delta}\right\rVert_{\mathcal L^2(\mu)}^2
  \le \frac{1}{\lfloor n/2\rfloor}\int_{\{q(t)\ge\delta\}}\frac{m_2(t)}{q(t)}
       \int_{\mathbb R^d} q(x)K_\nu(x-t)^2\,\mathrm d x\,\mathrm d t.
\]
By \cref{lem:tail-level-sets}, $q(t)\ge\delta$ implies $\|t\|_1\le R_\delta$, so $q(x)\le\Gamma_{\nu,\delta}q(t)$ on the kernel support by \eqref{eq:localized-gamma}, cancelling $1/q(t)$. Using $m_2(t)\le B^2+\varsigma^2$, $\|K_\nu\|_2^2=\nu^d\|\tau_u\|_2^2$, and $\mathrm{Leb}\{t:q(t)\ge\delta\}\le C\Lambda(\delta)$ (\cref{lem:tail-level-sets}), we obtain
\[
  \mathbb E_{f}\left\lVert \widetilde f_{\nu,\delta,n}^{\rm thr}-b_{\nu,\delta}\right\rVert_{\mathcal L^2(\mu)}^2
  \le (B^2+\varsigma^2)\Gamma_{\nu,\delta}\frac{\left\lVert K_\nu\right\rVert_2^2}{\lfloor n/2\rfloor}\,\mathrm{Leb}\{t:q(t)\ge\delta\}
  \le C(B^2+\varsigma^2)\Gamma_{\nu,\delta}\|\tau_u\|_2^2\frac{\nu^d}{\lfloor n/2\rfloor}\Lambda(\delta).
\]
Finally, since $|f|\le B$, clipping at any $T\ge B$ cannot increase the squared error.
\end{proof}

\begin{proof}[Proof of \cref{thm:threshold-upper}]
For sufficiently large $n$, we have $\widetilde k_n=k_n$, $p_n\le n^{-3}$, and $T_n\ge B$. Evaluating \cref{thm:threshold-risk} at $\delta_n=\lfloor n/2\rfloor^{-1}$ and at the comparison scale $\nu_n\in\mathcal V_n$ of \cref{lem:adaptive-grid} (using \eqref{eq:comparison-density} and \eqref{eq:comparison-balance}) gives, after clipping at $T_n$,
\[
 \mathbb E_{f}\|g_{\nu_n,n}^{\rm thr}-f\|_{\mathcal L^2(\mu)}^2
 \le C(H_n/\lfloor n/2\rfloor)^{2s/(2s+d)}.
\]
Applying \cref{lem:adaptive-selection} conditionally on the training data, bounding the minimum candidate risk by that of $g_{\nu_n,n}^{\rm thr}$, and taking expectations yields
\begin{equation}
 \mathbb E_{f}\|\widehat f_n^{\rm thr}-f\|_{\mathcal L^2(\mu)}^2
 \le C(H_n/\lfloor n/2\rfloor)^{2s/(2s+d)}
      +C_{B,\varsigma}n^{-3/4}\log(en).
 \label{eq:adaptive-threshold-intermediate}
\end{equation}
Here we used $\lfloor n/2\rfloor\asymp n$, $k_n=O(\log(en))$, and $T_n^2=\lfloor n/2\rfloor^{1/4}$. Since $2s/(2s+d)\le2/3$, the calibration remainder is of smaller order, and $H_n\le C\{\log(en)\}^{d/a_q}$ gives \eqref{eq:threshold-rate}. For the finitely many smaller sample sizes, $|\widehat f_n^{\rm thr}|\le T_n$ gives risk at most $(T_n+B)^2$, which is covered uniformly by enlarging $C$.
\end{proof}

\subsubsection{Local-average candidates and the network estimator}

In the tail and wherever the population kernel mass is small, we control the risk using the fact that the observation weights sum to at most one. In the remaining region, we distinguish two cases according to whether the empirical kernel mass is at least half its population mean. When it is, local log-density regularity and the Sobolev translation estimate control the bias, and second moments control the variance; otherwise, Chebyshev's inequality bounds the probability of the complementary event.

\begin{proposition}[Risk of the local-average candidates]
\label{prop:relu-normalized-risk}
Suppose that \cref{ass:regression,ass:design,ass:tail} hold, fix $u$ satisfying \cref{def:kernel}, and impose \eqref{eq:regression-target-bounds}. For $n\ge2$, $\nu\ge1$, and $0<\eta\le1$, let
\[
 \widehat f^{\rm loc}_{\nu,\eta,n}(x)
 =\frac{\widehat r_{\nu,n}(x)}{\max\{\widehat q_{\nu,n}(x),\eta\}}.
\]
Then
\begin{equation}
 \mathbb E_{f}\|\widehat f^{\rm loc}_{\nu,\eta,n}-f\|_{\mathcal L^2(\mu)}^2
 \le C\Gamma_{\nu,\eta}^2
 \left\{\nu^{-2s}+\left(\eta+\frac{\nu^d}{\lfloor n/2\rfloor}\right)\Lambda(\eta)\right\}.
 \label{eq:unclipped-local-risk}
\end{equation}
For any $T\ge B$ and $\varepsilon>0$, the risk of $\Psi^T_{\eta,M_\nu,\varepsilon}(\widehat r_{\nu,n},\widehat q_{\nu,n})$ satisfies \eqref{eq:unclipped-local-risk} with a modified constant and an added term $2\varepsilon^2$, where the constant depends only on $s,d,L,B,\varsigma,u$, and the design parameters.
\end{proposition}

\begin{proof}
Abbreviate $K_\nu=\tau_{u,\nu}$ and write the population kernel means as
\[
 D_\nu(x)=\mathbb E K_\nu(x-X),\qquad
 N_\nu(x)=\mathbb E\{YK_\nu(x-X)\}.
\]
On $B_\eta=\{x:\|x\|_1\le R_\eta\}$, every $t$ with $K_\nu(x-t)>0$ satisfies $\|t\|_1\le R_\eta+1$, so \eqref{eq:localized-gamma} gives
\begin{equation}
 \Gamma_{\nu,\eta}^{-1}q(x)\le D_\nu(x)\le\Gamma_{\nu,\eta}q(x).
 \label{eq:localized-Dq-comparison}
\end{equation}
In particular, $D_\nu(x)\le2\eta$ on $B_\eta$ implies $q(x)\le2\Gamma_{\nu,\eta}\eta$. Combining this with \cref{lem:tail-level-sets} yields
\begin{equation}
 \begin{gathered}
 \mathrm{Leb}(B_\eta)\le C\Lambda(\eta),\qquad
 \mu(B_\eta^c)\le C\eta\Lambda(\eta),\\
 \mu\left(B_\eta\cap\{D_\nu\le2\eta\}\right)
       \le C\Gamma_{\nu,\eta}\eta\Lambda(\eta).
 \end{gathered}
 \label{eq:localized-level-set-bounds}
\end{equation}

We write $\widehat f^{\rm loc}_{\nu,\eta,n}(x)=\sum_{i=1}^{\lfloor n/2\rfloor} w_i(x)Y_i$ with weights
\[
 w_i(x)=\frac{K_\nu(x-X_i)}{\lfloor n/2\rfloor\max\{\widehat q_{\nu,n}(x),\eta\}}.
\]
These weights are nonnegative and satisfy $\sum_i w_i(x)\le1$, so $\sum_i w_i(x)^2\le1$ and $|\sum_i w_i(x)f(X_i)-f(x)|\le2B$. Conditionally on $X_1,\ldots,X_{\lfloor n/2\rfloor}$, independence of the responses gives
\begin{equation}
 \begin{split}
 &\mathbb E\left[\{\widehat f^{\rm loc}_{\nu,\eta,n}(x)-f(x)\}^2\mid X_1,\ldots,X_{\lfloor n/2\rfloor}\right]\\
 &\quad=\left\{\sum_iw_i(x)f(X_i)-f(x)\right\}^2
       +\sum_iw_i(x)^2\operatorname{Var}(Y_i\mid X_i)
 \le4B^2+\varsigma^2.
 \end{split}
 \label{eq:conditional-local-risk}
\end{equation}
By \eqref{eq:localized-level-set-bounds} and \eqref{eq:conditional-local-risk}, the region $B_\eta^c\cup(B_\eta\cap\{D_\nu\le2\eta\})$ contributes at most $C\Gamma_{\nu,\eta}\eta\Lambda(\eta)$ to the risk.

On the remaining set $A_\eta=B_\eta\cap\{D_\nu>2\eta\}$, write $\widehat D(x)=\widehat q_{\nu,n}(x)$ and $G_x=\{\widehat D(x)\ge D_\nu(x)/2\}$. On $G_x$, we have $\widehat D(x)\ge D_\nu(x)/2>\eta$, so the floor is inactive and
\[
 |\widehat f^{\rm loc}_{\nu,\eta,n}(x)-f(x)|^2\mathbf1_{G_x}
 \le\frac4{D_\nu(x)^2}
 \left|\frac{1}{\lfloor n/2\rfloor}\sum_{i=1}^{\lfloor n/2\rfloor}\{Y_i-f(x)\}K_\nu(x-X_i)\right|^2.
\]
The expected square of the average is its squared mean plus its variance. For the squared-mean term, normalise the mean by $D_\nu(x)$ to obtain
\[
 \frac{N_\nu(x)-f(x)D_\nu(x)}{D_\nu(x)}
 =\int_{\mathbb R^d} K_\nu(x-t)\{f(t)-f(x)\}\frac{q(t)}{D_\nu(x)}\,\mathrm dt.
\]
Both factors of $q(t)/D_\nu(x)=\{q(t)/q(x)\}\{q(x)/D_\nu(x)\}$ are at most $\Gamma_{\nu,\eta}$ on the kernel support. Applying Jensen's inequality with respect to the probability density $K_\nu(x-t)q(t)/D_\nu(x)$ therefore bounds the squared normalised mean by
\[
 \Gamma_{\nu,\eta}^2
 \int_{\mathbb R^d} K_\nu(x-t)|f(t)-f(x)|^2\,\mathrm dt.
\]
Integrating against $q(x)\,\mathrm dx$, using $q\le q_+$, and applying \cref{lem:analytic-facts} bounds this bias contribution by $C\Gamma_{\nu,\eta}^2\nu^{-2s}$.

For the variance on $G_x$, using $\mathbb E[(Y-f(x))^2\mid X=t]\le4B^2+\varsigma^2$ and $K_\nu^2\le\|K_\nu\|_\infty K_\nu$ yields
\[
 \mathbb E[\{Y-f(x)\}^2K_\nu(x-X)^2]
 \le(4B^2+\varsigma^2)\|K_\nu\|_\infty D_\nu(x).
\]
One factor of $D_\nu(x)$ cancels; using $q(x)/D_\nu(x)\le\Gamma_{\nu,\eta}$ on $A_\eta$, $\|K_\nu\|_\infty=\nu^d\|\tau_u\|_\infty$, and $\mathrm{Leb}(A_\eta)\le C\Lambda(\eta)$, we obtain
\[
 \frac{1}{\lfloor n/2\rfloor}\int_{A_\eta}\frac{q(x)}{D_\nu(x)^2}
       \mathbb E\left[\{Y-f(x)\}^2K_\nu(x-X)^2\right]\,\mathrm dx
 \le C\Gamma_{\nu,\eta}\frac{\nu^d}{\lfloor n/2\rfloor}\Lambda(\eta).
\]
On the complementary event $G_x^c$ (which depends only on $X_1,\ldots,X_{\lfloor n/2\rfloor}$), \eqref{eq:conditional-local-risk} bounds the pointwise contribution by $(4B^2+\varsigma^2)\mathbb P(G_x^c)$, and Chebyshev's inequality gives
\[
 \mathbb P(G_x^c)\le\frac{4\operatorname{Var}(\widehat D(x))}{D_\nu(x)^2}
 \le\frac{4\|K_\nu\|_\infty}{\lfloor n/2\rfloor D_\nu(x)}.
\]
Integrating against $q(x)\,\mathrm dx$ over $A_\eta$ and using $q(x)/D_\nu(x)\le\Gamma_{\nu,\eta}$ bounds this contribution by $C\Gamma_{\nu,\eta}\nu^d\Lambda(\eta)/\lfloor n/2\rfloor$. Since $\Gamma_{\nu,\eta}\ge1$, summing all contributions proves \eqref{eq:unclipped-local-risk}.

Finally, by \cref{lem:relu-normalizer} and the identity following \eqref{eq:clipped-normalizer}, $\Psi^T_{\eta,M_\nu,\varepsilon}(\widehat r_{\nu,n},\widehat q_{\nu,n})$ approximates $\Pi_T(\widehat f^{\rm loc}_{\nu,\eta,n})$ within $\varepsilon$ almost everywhere. Using $\|a+b\|^2\le2\|a\|^2+2\|b\|^2$ together with $T\ge B\ge\|f\|_\infty$ gives
\[
\begin{aligned}
 &\mathbb E_{f}\left\|
   \Psi^T_{\eta,M_\nu,\varepsilon}(\widehat r_{\nu,n},\widehat q_{\nu,n})-f
   \right\|_{\mathcal L^2(\mu)}^2\\
 &\quad\le
   2\mathbb E_{f}\left\|
   \Pi_T(\widehat f^{\rm loc}_{\nu,\eta,n})-f
   \right\|_{\mathcal L^2(\mu)}^2+2\varepsilon^2
 \le
   2\mathbb E_{f}\left\|
   \widehat f^{\rm loc}_{\nu,\eta,n}-f
   \right\|_{\mathcal L^2(\mu)}^2+2\varepsilon^2.
\end{aligned}
\]
\end{proof}

\begin{proof}[Proof of \cref{thm:adaptive-net}]
For sufficiently large $n$, we have $T_n\ge B$, $\widetilde k_n=k_n$, and $p_n\le n^{-3}$. Evaluating \cref{prop:relu-normalized-risk} at the comparison scale $\nu_n\in\mathcal V_n$ of \cref{lem:adaptive-grid} (with $\eta_{\nu_n,n}=\nu_n^d/\lfloor n/2\rfloor$, $\varepsilon_n=\lfloor n/2\rfloor^{-1/2}$, and bounds \eqref{eq:comparison-density}--\eqref{eq:comparison-balance}) yields
\[
 \mathbb E_{f}\|g_{\nu_n,n}^{\rm NW}-f\|_{\mathcal L^2(\mu)}^2
 \le C(H_n/\lfloor n/2\rfloor)^{2s/(2s+d)}+2\lfloor n/2\rfloor^{-1}.
\]
Bounding the minimum in \cref{lem:adaptive-selection} by the risk at $\nu_n$ and taking expectations over the training sample bounds the risk of $\widehat f_n^{\rm NW}$ by a constant multiple of $(H_n/\lfloor n/2\rfloor)^{2s/(2s+d)}+\lfloor n/2\rfloor^{-1}$ plus the calibration remainder $C_{B,\varsigma}n^{-3/4}\log(en)$. Since $2s/(2s+d)\le2/3$, both $\lfloor n/2\rfloor^{-1}$ and the calibration remainder are of smaller order, yielding \eqref{eq:adaptive-net-rate}. For smaller sample sizes, we use $|\widehat f_n^{\rm NW}|\le T_n$ to bound the risk uniformly, as in the proof of \cref{thm:threshold-upper}.
\end{proof}

\subsubsection{The integrated second-moment condition}
\label{app:integrated-moment-details}

The ratios $\chi_\nu$ satisfy $1\le\chi_\nu\le\chi_1$ for $\nu\ge1$. Since the supremum in \cref{ass:finite-energy} includes $\nu=1$, we can equivalently write the condition as
\[
 \int_{\mathbb R^d}m_{2,f}(t)\chi_1(t)\,\mathrm dt\le S_2
\]
uniformly over the regression functions and noise laws in the restricted oracle class. Bounded conditional variance alone therefore does not imply \cref{ass:finite-energy}, and the condition need not hold even in the absence of noise. For a standard Gaussian design in dimension one,
\[
 \chi_1(t)=e^{|t|-1/2},\qquad |t|\ge1.
\]
The function $f(t)=(1+t^2)^{-1}$ belongs to $\mathcal W^{1,2}(\mathbb R)\cap\mathcal L^\infty(\mathbb R)$, but $f(t)^2\chi_1(t)$ is not integrable. By contrast, $f(t)=e^{-t^2}$ and $\operatorname{Var}(Y\mid X=t)=\varsigma_\xi^2e^{-2t^2}$ satisfy the condition, as verified in Appendix~\ref{app:numerical-model-check}.

\subsubsection{Candidates for the full-density oracle estimator}

Under \cref{ass:finite-energy}, each inverse-density summand is square integrable as an $\mathcal L^2(\mu)$-valued random element, and thus the risk of $\widetilde f_{\nu,n}^{\rm full}$ decomposes into squared bias and variance.

\begin{lemma}[Risk of a candidate for the full-density oracle estimator]
\label{lem:unlocalized-candidate}
Under the hypotheses of \cref{thm:finite-energy-upper}, for all $n\ge2$ and $\nu\ge1$,
\begin{equation}
 \mathbb E_{f}\|\widetilde f_{\nu,n}^{\rm full}-f\|_{\mathcal L^2(\mu)}^2
 \le C_{s,d}q_+L^2M_s(\tau_u)^2\nu^{-2s}
       +S_2\|\tau_u\|_2^2\frac{\nu^d}{\lfloor n/2\rfloor}.
 \label{eq:finite-energy-explicit}
\end{equation}
The bound remains valid after clipping at any $T\ge B$.
\end{lemma}

\begin{proof}
Write $K_\nu=\tau_{u,\nu}$. Since $K_\nu(x-t)>0$ implies $\|x-t\|_1\le\nu^{-1}$ and hence $q(x)/q(t)\le\chi_\nu(t)$, Tonelli's theorem and \cref{ass:finite-energy} yield
\[
 \mathbb E_{f}\left\|\frac{Y}{q(X)}K_\nu(\cdot-X)\right\|_{\mathcal L^2(\mu)}^2
 =\int_{\mathbb R^d}\frac{m_{2,f}(t)}{q(t)}\int_{\mathbb R^d} q(x)K_\nu(x-t)^2\,\mathrm dx\,\mathrm dt
 \le S_2\|K_\nu\|_2^2.
\]
In expectation, $1/q(X)$ cancels $q$, giving mean $b_\nu=K_\nu*f$. By independence across the $\lfloor n/2\rfloor$ training observations,
\[
 \mathbb E_{f}\|\widetilde f_{\nu,n}^{\rm full}-f\|_{\mathcal L^2(\mu)}^2
 \le\|b_\nu-f\|_{\mathcal L^2(\mu)}^2+\frac{S_2\|K_\nu\|_2^2}{\lfloor n/2\rfloor}.
\]
Bounding the bias via $q\le q_+$ and \cref{lem:smoothing}, substituting $\|K_\nu\|_2^2=\nu^d\|\tau_u\|_2^2$, and noting that clipping at $T\ge B\ge\|f\|_\infty$ cannot increase the error completes the proof.
\end{proof}

\begin{proof}[Proof of \cref{thm:finite-energy-upper}]
The variance bound in \cref{lem:unlocalized-candidate} involves $S_2$ with no volume factor $H_n$. For sufficiently large $n$, we have $T_n\ge B$, $\widetilde k_n=k_n$, and $p_n\le n^{-3}$. To balance the squared-bias and variance bounds in \eqref{eq:finite-energy-explicit}, we choose a dyadic scale $\nu_n\in\mathcal V_n$ with $\tfrac12\lfloor n/2\rfloor^{1/(2s+d)}\le\nu_n\le \lfloor n/2\rfloor^{1/(2s+d)}$ and apply \cref{lem:unlocalized-candidate} to obtain
\[
 \mathbb E_{f}\|g_{\nu_n,n}^{\rm full}-f\|_{\mathcal L^2(\mu)}^2
 \le C \lfloor n/2\rfloor^{-2s/(2s+d)}.
\]
We apply \cref{lem:adaptive-selection}, average over the training data, and use that the calibration remainder $O(n^{-3/4}\log(en))$ is of smaller order than $n^{-2s/(2s+d)}$. Enlarging $C$ to cover the finitely many smaller sample sizes then gives \eqref{eq:adaptive-unlocalized-rate}.
\end{proof}

\subsection{Minimax lower bounds}
\label{app:proof-lower-bound}

For probability measures $P$ and $Q$ on a measurable space $E$, write $\mathrm{KL}(P,Q)=\int_E\log(\mathrm dP/\mathrm dQ)\,\mathrm dP$ when $P$ is absolutely continuous with respect to $Q$, and $\mathrm{KL}(P,Q)=\infty$ otherwise.

\begin{lemma}[Assouad's lemma]
\label{lem:assouad}
Let $\Theta=\{-1,1\}^N$, and let $(P_\theta)_{\theta\in\Theta}$ be a family of probability laws. Suppose that, for a loss metric $d$, the parameter values $f_\theta$ satisfy
\[
  d(f_\theta,f_{\theta'})^2\ge \Delta^2\sum_{j=1}^N\mathbf 1\{\theta_j\ne\theta'_j\}
\]
and that $\mathrm{KL}(P_\theta,P_{\theta'})\le\kappa$ whenever $\theta'$ differs from $\theta$ in a single coordinate. Then
\[
  \inf_{\widehat f}\sup_{\theta\in\Theta}
  \mathbb E_\theta d(\widehat f,f_\theta)^2
  \ge \frac{N\Delta^2}{8}\left(1-\sqrt{\kappa/2}\right).
\]
This follows from the total-variation version of Assouad's lemma together with Pinsker's inequality \citep[Theorem~2.12(ii) and Lemma~2.5]{tsybakov2009nonparametric}.
\end{lemma}

\begin{proof}[Proof of \cref{thm:lower-main}]
We apply \cref{lem:assouad} to linear combinations of disjoint smooth bumps supported inside $Q$, using $q\ge q_-$ to separate the alternatives in $\mathcal L^2(\mu)$ and $q\le q_+$ to bound the Kullback--Leibler divergence. Let $Q_0\subset Q$ be a closed subcube with nonempty interior at positive distance from $\mathbb R^d\setminus Q$, and fix a nonzero $\varphi\in\mathcal C_c^\infty((-1/4,1/4)^d)$. For small $h>0$, choose centres $x_1,\ldots,x_{N_h}\in Q_0$ such that the cubes $x_j+h[-1/4,1/4]^d$ are pairwise disjoint subsets of $Q_0$ with $N_h\ge c_0h^{-d}$. For each $\theta\in\{-1,1\}^{N_h}$, define
\[
  f_\theta(x)=\lambda h^s\sum_{j=1}^{N_h}\theta_j
  \varphi\left(\frac{x-x_j}{h}\right),
\]
with $\lambda>0$ to be fixed below.

Disjointness reduces the norm computation to scaling individual bumps, giving
\[
  \sup_\theta \left\lVert f_\theta\right\rVert_{\mathcal W^{s,2}(\mathbb R^d)}\le C\lambda,
  \qquad
  \sup_\theta \left\lVert f_\theta\right\rVert_{\infty}\le C\lambda.
\]
Indeed, for $0<s<1$ each bump has squared seminorm $\lambda^2h^d[\varphi]_{\mathcal W^{s,2}}^2$ and \cref{lem:disjoint-bumps} bounds the seminorm squared of the sum by twice the sum of the individual squared seminorms; for $s=1$, the squared gradient norm equals $N_h\lambda^2h^d\|\nabla\varphi\|_2^2$. In both cases $\|f_\theta\|_2^2=N_h\lambda^2h^{2s+d}\|\varphi\|_2^2$. Packing inside $Q_0$ ensures $N_h\le Ch^{-d}$, so $\|f_\theta\|_{\mathcal W^{s,2}}^2\le C\lambda^2$. Thus $f_\theta$ belongs to the target class whenever $L\ge L_0$ and $B\ge B_0$ for suitable $L_0,B_0$ proportional to $\lambda$.

Whenever $\theta'$ differs from $\theta$ in a single coordinate, only one bump contributes, and $q\ge q_-$ on $Q_0$ yields
\[
  \left\lVert f_\theta-f_{\theta'}\right\rVert_{\mathcal L^2(\mu)}^2
  \ge 4q_-\lambda^2h^{2s+d}\left\lVert\varphi\right\rVert_2^2.
\]
Disjointness implies that for general $\theta,\theta'$, $\|f_\theta-f_{\theta'}\|_{\mathcal L^2(\mu)}^2$ is at least this bound times the Hamming distance between $\theta$ and $\theta'$. For neighbouring $n$-sample laws sharing the covariate distribution $\mu$ and differing only in conditional Gaussian means, we use $q\le q_+$ to obtain
\[
  \mathrm{KL}(P_\theta,P_{\theta'})
  =\frac{n}{2\varsigma^2}
  \left\lVert f_\theta-f_{\theta'}\right\rVert_{\mathcal L^2(\mu)}^2
  \le C\lambda^2 n h^{2s+d}.
\]
Take $h=h_n=c_h n^{-1/(2s+d)}$ for small $c_h$ and choose $\lambda>0$ such that $\mathrm{KL}(P_\theta,P_{\theta'})\le\kappa<1$ for neighbouring pairs. Applying \cref{lem:assouad} with $N=N_{h_n}$ and $\Delta^2=4q_-\lambda^2h_n^{2s+d}\|\varphi\|_2^2$ yields
\[
  \inf_{\bar f_n}\sup_{\theta\in\{-1,1\}^{N_{h_n}}}
  \mathbb E_\theta\left\lVert \bar f_n-f_\theta\right\rVert_{\mathcal L^2(\mu)}^2
  \ge C N_{h_n}\lambda^2h_n^{2s+d}
  \ge c n^{-2s/(2s+d)}
\]
for all sufficiently large $n$. For the remaining sample sizes, a two-point test with small fixed bump width suffices upon reducing $c$.
\end{proof}

\subsection{Minimax lower bound under the integrated second-moment condition}
\label{app:full-oracle-lower-bound}

The compactly supported alternatives in the proof of \cref{thm:lower-main} also provide a lower bound under \cref{ass:finite-energy}. We take conditionally Gaussian noise with variance $\varsigma^2$ on the cube $Q$ and zero outside $Q$. Both the regression functions and the responses then vanish outside $Q$, and \cref{ass:design} bounds $\chi_1$ on $Q$. Given any $S_2>0$, we can choose the noise variance and bump amplitude sufficiently small that \cref{ass:finite-energy} holds uniformly over these alternatives. Since the conditional response laws of the alternatives agree outside $Q$, the Kullback--Leibler calculation in Appendix~\ref{app:proof-lower-bound} is unchanged. The resulting lower bound $cn^{-2s/(2s+d)}$ establishes minimax optimality of \cref{thm:finite-energy-upper} within its restricted model class.

\section{Network constructions}
\label{app:proofs-network}

\subsection{Kernel networks}
\label{app:kernel-networks}

\begin{proof}[Proof of \cref{prop:tent-networks}]
Let $S(x)=\sum_{r=1}^d\{(\nu(x_r-z_r))_++(\nu(z_r-x_r))_+\}=\nu\|x-z\|_1$, computed by $2d$ first-layer ReLU units. Replacing the outer positive part in \eqref{eq:tent-network} by $\rho_u$ gives $\tau_{u,\nu}(x-z)=\nu^dc_u^{-1}\rho_u(1-S(x))$, using one second-layer unit; combining $m$ parallel blocks linearly proves (i). For (ii), let $a_0$ denote the slope of $u$ on $(t_0,t_1)$ and $a_l$ the jump in slope at $t_l$ for $1\le l<N_{\mathrm{aff}}$, so that $u(t)=a_0t+\sum_{l=1}^{N_{\mathrm{aff}}-1}a_l(t-t_l)_+$ on $[0,1]$. Since $S(x)\ge0$ and $((1-S)_+-t_l)_+=(1-t_l-S)_+$ for $t_l\ge0$, we have
\[
 \tau_{u,\nu}(x-z)=\nu^dc_u^{-1}\sum_{l=0}^{N_{\mathrm{aff}}-1}a_l\,(1-t_l-S(x))_+,
\]
which requires $N_{\mathrm{aff}}$ second-layer ReLU units per kernel.
\end{proof}

\subsection{Construction of the clipped-ratio network}

For $0\le z\le M$, clipping the numerator at $TM$ leaves the final clipped ratio unchanged. If $|r|\le TM$, the numerator is unchanged; otherwise, $\max\{z,\eta\}\le M$ makes both ratios have magnitude at least $T$ and the same sign. This proves the identity following \eqref{eq:clipped-normalizer}.

We allocate half the error tolerance to reciprocal interpolation (after multiplying by the clipped numerator) and half to the product approximation; since the outer clipping map $\Pi_T$ is $1$-Lipschitz, the total error is at most their sum.

\begin{proof}[Proof of \cref{lem:relu-normalizer}]
Put $\varepsilon_*=\min\{\varepsilon,1\}$ and $R=TM$, and define
\begin{equation}
 \rho^T_{\eta,M,\varepsilon}
 =\min\left\{1,\left(\frac{\varepsilon_*\eta}{2R}\right)^{1/2}\right\}.
 \label{eq:rho-tent-normalizer}
\end{equation}
Write $K=K^T_{\eta,M,\varepsilon}$, $J=J^T_{\eta,M,\varepsilon}$, and $U=U^T_{\eta,M,\varepsilon}$. Set $K=0$ if $M=\eta$, and otherwise
\begin{equation}
 K
 =\left\lceil\frac{\log(M/\eta)}{\log\left((1+\rho^T_{\eta,M,\varepsilon})^2\right)}\right\rceil.
 \label{eq:K-tent-normalizer}
\end{equation}
Set the number of subintervals for the square interpolant and total unit count to
\begin{equation}
 J
 =\left\lceil\left(\frac{6R}{\eta\varepsilon_*}\right)^{1/2}\right\rceil,
 \qquad
 U=K+3J+2.
 \label{eq:U-tent-normalizer}
\end{equation}

Let $a_{\eta}(z)=1/\max\{z,\eta\}$ on $[0,M]$. If $M=\eta$, set $a_K(z)=1/\eta$. For $M>\eta$, put $\gamma=(1+\rho^T_{\eta,M,\varepsilon})^2$ and define the geometric grid $z_j=\eta\gamma^j$ for $0\le j<K$ with $z_K=M$, so $z_{j+1}/z_j\le\gamma$. Let $a_K$ equal $1/\eta$ on $[0,\eta]$ and be the piecewise-linear interpolant of $z\mapsto1/z$ at $z_0,\ldots,z_K$ on $[\eta,M]$.

For $0<a<b$, the linear interpolant $\ell$ of $z\mapsto1/z$ on $[a,b]$ has error
\[
  0\le \ell(z)-\frac1z=\frac{(z-a)(b-z)}{abz},
  \qquad a\le z\le b,
\]
which attains its maximum $(\sqrt{b/a}-1)^2/b$ at $z=\sqrt{ab}$. On each subinterval of $[\eta,M]$, $b/a\le\gamma$ and $b\ge\eta$, whence
\begin{equation}
  \sup_{0\le z\le M}\left|a_K(z)-a_{\eta}(z)\right|
  \le \frac{\left(\rho^T_{\eta,M,\varepsilon}\right)^2}{\eta}
  \le \frac{\varepsilon_*}{2R}.
  \label{eq:reciprocal-interpolation-error}
\end{equation}
Because the slope of $a_K$ changes only at $z_0,\ldots,z_{K-1}$, $K$ shifted ReLUs realise \citep[Section~4]{safran2017depth}
\[
  a_K(z)=\frac1{\eta}+\sum_{j=0}^{K-1} b_j\sigma(z-z_j),
\]
where for $K\ge1$ the slopes are $s_j=(z_{j+1}^{-1}-z_j^{-1})/(z_{j+1}-z_j)$ ($0\le j\le K-1$), with $b_0=s_0$ and $b_j=s_j-s_{j-1}$ for $1\le j\le K-1$.

Next, let $S_J$ be the piecewise-linear interpolant of $t\mapsto t^2$ on $[0,2]$ with mesh $h=2/J$:
\[
  S_J(t)=h t+2h\sum_{j=1}^{J-1}\sigma(t-jh).
\]
Since $(t^2)''=2$, the error on each subinterval is at most $h^2/4=J^{-2}$, so $\sup_{0\le t\le2}|S_J(t)-t^2|\le J^{-2}$. Using $uv=((u+v)^2-u^2-v^2)/2$ \citep[Proposition~3]{yarotsky2017error}, define
\[
  P_J(u,v)=\frac12\left(S_J(u+v)-S_J(u)-S_J(v)\right),
  \qquad 0\le u,v\le1.
\]
Since $u,v,u+v\in[0,2]$,
\begin{equation}
  \sup_{0\le u,v\le1}\left|P_J(u,v)-uv\right|\le \frac{3}{2J^2}.
  \label{eq:tent-product-error}
\end{equation}
Substituting $S_J$ into $P_J$ cancels the linear terms, leaving $3(J-1)$ ReLU units: $\sigma(u+v-jh)$, $\sigma(u-jh)$, and $\sigma(v-jh)$ for $j=1,\ldots,J-1$.

We clip the numerator exactly with two ReLU units via $r_c=\Pi_R(r)=-R+\sigma(r+R)-\sigma(r-R)$, and map $r_c$ and $a_K(z)$ into $[0,1]$ via
\[
  u_r=\frac{r_c+R}{2R},
  \qquad
  v_z=\eta a_K(z).
\]
For $r\in\mathbb R$ and $0\le z\le M$, we have $u_r\in[0,1]$; the bound $0<a_K(z)\le\eta^{-1}$ implies $v_z\in[0,1]$. Writing $r_c a_K(z)=(2R/\eta)u_rv_z-(R/\eta)v_z$, we approximate it by
\[
  \mathcal T^T_{\eta,M,\varepsilon}(r,z)
  =\frac{2R}{\eta}P_J(u_r,v_z)-\frac{R}{\eta}v_z.
\]
By \eqref{eq:U-tent-normalizer} and \eqref{eq:tent-product-error}, $|\mathcal T^T_{\eta,M,\varepsilon}(r,z)-r_ca_K(z)|\le(2R/\eta)(3/(2J^2))\le\varepsilon_*/2$, while $|r_c|\le R$ and \eqref{eq:reciprocal-interpolation-error} give $|r_ca_K(z)-r_ca_\eta(z)|\le\varepsilon_*/2$. Adding these bounds yields $|\mathcal T^T_{\eta,M,\varepsilon}(r,z)-r_c a_\eta(z)|\le\varepsilon_*\le\varepsilon$ for all $r\in\mathbb R$ and $0\le z\le M$. Applying exact outer clipping with two ReLUs,
\[
  \Psi^T_{\eta,M,\varepsilon}(r,z)=\Pi_T\left(\mathcal T^T_{\eta,M,\varepsilon}(r,z)\right),
\]
gives \eqref{eq:normalizer-approx} since $\Pi_T$ is $1$-Lipschitz and $\Phi^T_{\eta,M}(r,z)=\Pi_T(r_ca_\eta(z))$.

In the first layer, we use $K$ units for $a_K$ and $2$ for $r_c$. The second layer uses $3(J-1)$ units for $P_J$ and $1$ unit implementing $\sigma(v_z)$, which equals $v_z$ on $0\le z\le M$ and extends the network to all of $\mathbb R^2$. Finally, the third layer uses $2$ units for outer clipping $\Pi_T$, giving a total unit count of $K+2+3(J-1)+1+2=K+3J+2=U$.
\end{proof}

\subsection{Size of the selected networks}

\begin{lemma}[Normaliser size under the adaptive tuning]
\label{lem:normalizer-unit-scaling}
Under \eqref{eq:adaptive-tuning} with $M_\nu=\max\{1,\|\tau_u\|_\infty\nu^d\}$,
\[
 \max_{\nu\in\mathcal V_n}
 U^{T_n}_{\eta_{\nu,n},M_\nu,\varepsilon_n}
 \le C_{u,d} \lfloor n/2\rfloor^{13/16}\log(e\lfloor n/2\rfloor),\qquad n\ge2.
\]
\end{lemma}

\begin{proof}
Since $\nu^d\ge1$ on $\mathcal V_n$,
\[
 \frac{M_\nu}{\eta_{\nu,n}}\le C_{u,d} \lfloor n/2\rfloor,
 \qquad
 \frac{T_nM_\nu}{\eta_{\nu,n}\varepsilon_n}
 \le C_{u,d} \lfloor n/2\rfloor^{13/8}.
\]
Hence $J^{T_n}_{\eta_{\nu,n},M_\nu,\varepsilon_n}\le C_{u,d} \lfloor n/2\rfloor^{13/16}$ and $(\rho^{T_n}_{\eta_{\nu,n},M_\nu,\varepsilon_n})^{-1}\le C_{u,d} \lfloor n/2\rfloor^{13/16}$ across $\mathcal V_n$ (with exponent $(1/8+1+1/2)/2=13/16$). For $0<\rho\le1$, $\log((1+\rho)^2)\ge\rho$ yields
\[
 K^{T_n}_{\eta_{\nu,n},M_\nu,\varepsilon_n}
 \le C_{u,d} \lfloor n/2\rfloor^{13/16}\log(e\lfloor n/2\rfloor),
\]
with $K=0$ when $M_\nu=\eta_{\nu,n}$. Substituting into \eqref{eq:U-tent-normalizer} proves the bound.
\end{proof}

\subsection{\texorpdfstring{Fixed interpolation of continuous $u$}{Fixed interpolation of continuous u}}
\label{app:fixed-profile-interpolation}

\begin{lemma}[Interpolation stability]
\label{lem:interpolation}
Let $u$ be continuous and nonnegative with $u(0)=0$ and $c_u>0$, and let $u_{k_{\mathrm{int}}}=I_{k_{\mathrm{int}}}u$ be its piecewise-affine interpolant on the uniform grid $0,1/k_{\mathrm{int}},\ldots,1$. Put $V_d=\mathrm{Leb}\{x:\|x\|_1\le1\}$ and $e_{k_{\mathrm{int}}}=\|u_{k_{\mathrm{int}}}-u\|_{\mathcal L^\infty([0,1])}$. If $e_{k_{\mathrm{int}}}\le\min\{c_u/(2V_d),\|u\|_{\mathcal L^\infty([0,1])}\}$, then $c_{u_{k_{\mathrm{int}}}}\ge c_u/2$ and there exist constants $C_{2,u},C_{\infty,u}$, depending only on $u$ and $d$, such that
\[
  \left\lVert \tau_{u_{k_{\mathrm{int}}}}\right\rVert_2\le C_{2,u},
  \qquad
  \left\lVert \tau_{u_{k_{\mathrm{int}}}}\right\rVert_\infty\le C_{\infty,u}.
\]
\end{lemma}

\begin{proof}
Since $|c_{u_{k_{\mathrm{int}}}}-c_u|\le V_d e_{k_{\mathrm{int}}}$, the condition on $e_{k_{\mathrm{int}}}$ ensures $c_{u_{k_{\mathrm{int}}}}\ge c_u/2$ and $\|u_{k_{\mathrm{int}}}\|_\infty\le2\|u\|_\infty$, giving
\[
  \left\lVert \tau_{u_{k_{\mathrm{int}}}}\right\rVert_2\le \frac{\left\lVert u_{k_{\mathrm{int}}}\right\rVert_\infty}{c_{u_{k_{\mathrm{int}}}}}V_d^{1/2}
  \le \frac{4\left\lVert u\right\rVert_\infty}{c_u}V_d^{1/2},
  \qquad
  \left\lVert \tau_{u_{k_{\mathrm{int}}}}\right\rVert_\infty\le\frac{4\left\lVert u\right\rVert_\infty}{c_u}.
\]
\end{proof}

\begin{proof}[Proof of \cref{prop:continuous-interpolation}]
Uniform continuity of $u$ on $[0,1]$ gives $\|I_{k_{\mathrm{int}}}u-u\|_\infty\to0$ as $k_{\mathrm{int}}\to\infty$: on each grid interval, the interpolation error is bounded by the maximum absolute difference between $u(t)$ and the values of $u$ at the interval endpoints. Since $c_u>0$, the tolerance in \eqref{eq:fixed-interpolation-choice} is positive, so a fixed $N_{\mathrm{int}}$ satisfying that condition can be chosen depending only on $u$ and $d$. Let $w=I_{N_{\mathrm{int}}}u$. Then $w(0)=u(0)=0$, and $w\ge0$ since it interpolates nonnegative values linearly on each subinterval. \Cref{lem:interpolation} gives $c_w\ge c_u/2>0$, so $w$ satisfies \cref{def:kernel}, and \cref{prop:tent-networks}(ii) applies with $N_{\mathrm{aff}}=N_{\mathrm{int}}$.
\end{proof}

\begin{proof}[Proof of \cref{thm:continuous-realization}]
By \cref{lem:interpolation} and \eqref{eq:fixed-interpolation-choice}, $\tau_w$ is a normalised kernel whose $\mathcal L^2$ and $\mathcal L^\infty$ norms are bounded in terms of $u$ and $d$ alone, with $M_s(\tau_w)\le1$. With the interpolated kernel, \cref{prop:relu-normalized-risk} bounds the local-average candidates, \cref{thm:threshold-risk} the density-threshold candidates and \cref{lem:unlocalized-candidate} the full-density candidates. Applying \cref{lem:adaptive-selection} to each candidate list and using the same comparison scales recovers the respective risk bounds in \cref{thm:adaptive-net,thm:threshold-upper,thm:finite-energy-upper}.

By \cref{prop:continuous-interpolation} and \cref{prop:tent-networks}(ii), each kernel $\tau_{w,\nu}(\cdot-z)$ is realised exactly by a two-hidden-layer ReLU network with $2d+N_{\mathrm{int}}$ hidden units. Placing $\lfloor n/2\rfloor$ such networks in parallel at centres $X_1,\ldots,X_{\lfloor n/2\rfloor}$ computes all training kernels using $\lfloor n/2\rfloor(2d+N_{\mathrm{int}})$ hidden units.

For the density-threshold and full-density oracle estimators, we combine these $\lfloor n/2\rfloor$ kernels with weights $Y_i\mathbf1\{q(X_i)\ge \lfloor n/2\rfloor^{-1}\}/\{\lfloor n/2\rfloor q(X_i)\}$ and $Y_i/\{\lfloor n/2\rfloor q(X_i)\}$, respectively. Applying a third hidden layer of $2$ ReLU units for $\Pi_{T_n}(t)=-T_n+\sigma(t+T_n)-\sigma(t-T_n)$ then realises each selected oracle estimator in at most three hidden layers and $\lfloor n/2\rfloor(2d+N_{\mathrm{int}})+2$ hidden units.

For $\widehat f_n^{\rm NW}[w]$, write $\widehat\nu$ for its selected inverse scale. Both $\widehat r_{\widehat\nu,n}$ and $\widehat q_{\widehat\nu,n}$, constructed with $\tau_w$, are linear combinations of the same $\lfloor n/2\rfloor$ kernel outputs. Feeding them into the three-hidden-layer normaliser of \cref{lem:relu-normalizer} yields at most five hidden layers and $\lfloor n/2\rfloor(2d+N_{\mathrm{int}})+U^{T_n}_{\eta_{\widehat\nu,n},M_{\widehat\nu},\varepsilon_n}$ hidden units. Applying \cref{lem:normalizer-unit-scaling} with the bound on $\|\tau_w\|_\infty$ from \cref{lem:interpolation} gives the stated unit count; since $\lfloor n/2\rfloor^{13/16}\log(e\lfloor n/2\rfloor)=o(\lfloor n/2\rfloor)$ and $\lfloor n/2\rfloor\asymp n$, all three selected estimators use $O(n)$ hidden units.
\end{proof}

\begin{corollary}[Interpolation level for H\"older-continuous $u$]
\label{cor:holder-interpolation}
Suppose that $u$ satisfies the hypotheses of \cref{prop:continuous-interpolation} and is $\gamma$-H\"older continuous on $[0,1]$:
\[
 |u(t)-u(t')|\le H_u|t-t'|^\gamma,\qquad t,t'\in[0,1],\qquad0<\gamma\le1.
\]
With $\delta_u=\min\{c_u/(2V_d),\|u\|_{\mathcal L^\infty([0,1])}\}$, condition \eqref{eq:fixed-interpolation-choice} holds whenever
\[
 N_{\mathrm{int}}\ge\max\left\{1,\left\lceil(H_u/\delta_u)^{1/\gamma}\right\rceil\right\}.
\]
\end{corollary}

\begin{proof}[Proof of \cref{cor:holder-interpolation}]
On any grid subinterval of length $1/k_{\mathrm{int}}$ containing $t$, $I_{k_{\mathrm{int}}}u(t)-u(t)$ is a convex combination of the differences obtained by subtracting $u(t)$ from each endpoint value, so $\gamma$-H\"older continuity gives $|I_{k_{\mathrm{int}}}u(t)-u(t)|\le H_uk_{\mathrm{int}}^{-\gamma}$. Choosing $N_{\mathrm{int}}$ as stated ensures $\|I_{N_{\mathrm{int}}}u-u\|_\infty\le\delta_u$, and thus \eqref{eq:fixed-interpolation-choice} holds.
\end{proof}

\section{Smoothing for \texorpdfstring{$1<s\le2$}{1<s<=2}}
\label{app:smooth-extension}

For $f\in\mathcal L^1(\mathbb R^d)$, define $\widehat f(\xi)=\int_{\mathbb R^d}e^{-i\xi^\top x}f(x)\,\mathrm dx$, with the same notation for its Plancherel extension to $\mathcal L^2(\mathbb R^d)$.

\begin{lemma}[Sobolev and Fourier norms]
\label{lem:fourier-facts}
For $p=2$ and $0<s\le1$, the Sobolev norms defined in \cref{sec:function-spaces} are equivalent to the Fourier/Bessel-potential norm. For $1<s\le2$, $\mathcal W^{s,2}(\mathbb R^d)$ denotes the Bessel-potential Sobolev space with norm
\[
  \left\lVert f\right\rVert_{\mathcal{H}^{s,2}}^2
  =(2\pi)^{-d}\int_{\mathbb{R}^d}(1+\left\lVert\xi\right\rVert_2^2)^s|\widehat f(\xi)|^2\,\mathrm{d}\xi.
\]
Plancherel's identity is $\left\lVert f\right\rVert_2^2=(2\pi)^{-d}\left\lVert\widehat f\right\rVert_2^2$.
For these norm equivalences, see \citet{leoni2017sobolev,leoni2023fractional}.
\end{lemma}

\begin{proposition}[Kernel bias for $1<s\le2$]
\label{prop:symmetric-bias}
Take $1<s\le2$ and let $u$ satisfy \cref{def:kernel}. For every $\nu>0$ and $f\in\mathcal{W}^{s,2}(\mathbb{R}^d)$,
\[
  \left\lVert \tau_{u,\nu}*f-f\right\rVert_2\le C_{s,d,u}\nu^{-s}\left\lVert f\right\rVert_{\mathcal{W}^{s,2}(\mathbb{R}^d)}.
\]
\end{proposition}

\begin{proof}
Symmetry of $\tau_u$ eliminates the sine term from its Fourier transform, and unit mass gives
\[
  1-\widehat{\tau_u}(\xi)=\int_{\mathbb{R}^d}\{1-\cos(\xi^\top z)\}\tau_u(z)\,\mathrm{d} z.
\]
For $1<s\le2$, combining $1-\cos t\le t^2/2$ ($|t|\le1$) with $1-\cos t\le2$ ($|t|\ge1$) yields $|1-\cos t|\le C_s|t|^s$ for all $t\in\mathbb R$, and hence
\[
  \left\lvert 1-\widehat{\tau_u}(\xi)\right\rvert\le C_s\left\lVert \xi\right\rVert_2^s\int_{\mathbb R^d}\left\lVert z\right\rVert_2^s\tau_u(z)\,\mathrm{d} z.
\]
Evaluating the Fourier multiplier at $\xi/\nu$ and applying Plancherel's identity gives
\[
\begin{aligned}
  \left\lVert \tau_{u,\nu}*f-f\right\rVert_2^2
  &=(2\pi)^{-d}\int_{\mathbb R^d}\left\lvert \widehat{\tau_u}(\xi/\nu)-1\right\rvert^2\left\lvert \widehat f(\xi)\right\rvert^2\,\mathrm{d}\xi \\
  &\le C\nu^{-2s}\int_{\mathbb R^d}(1+\left\lVert \xi\right\rVert_2^2)^s\left\lvert \widehat f(\xi)\right\rvert^2\,\mathrm{d}\xi.
\end{aligned}
\qedhere
\]
\end{proof}

\begin{remark}
\Cref{prop:symmetric-bias} controls the full-convolution bias for both density-oracle estimators (with the density-threshold oracle estimator additionally accounting for discarded tail observations). The unfloored, unclipped population smoother for the network estimator is the convolution ratio $\tau_{u,\nu}*(fq)/(\tau_{u,\nu}*q)$, which is not handled directly by this bound. For $s>2$, faster bias decay requires higher-order moment cancellations \citep[Section~4.1.3]{gine2016mathematical}. Since every nonnegative compactly supported probability density on $\mathbb R^d$ has a strictly positive second moment along each direction, signed or corrected kernels are required beyond $s=2$, whereas our construction uses nonnegative location-scale kernels \citep{nguyen2026mixtures}.
\end{remark}

\section{Verification of the numerical model}
\label{app:numerical-model-check}

\paragraph{Design and noise.}
The standard Gaussian density $q(x)=(2\pi)^{-1/2}\exp(-x^2/2)$ is positive everywhere with $q_+=(2\pi)^{-1/2}$. Whenever $|x|\vee|t|\le R$,
\[
  |\log q(x)-\log q(t)|=\frac12|x^2-t^2|\le R|x-t|,
\]
so \cref{ass:design} holds with $\beta=1$ and $L_q=1$. By the Gaussian density formula, \cref{ass:tail} holds with $Q_0=(2\pi)^{-1/2}$, $b_q=1/2$, and $a_q=2$. The noise $\xi=\varsigma_\xi f(X)\varepsilon$ satisfies \cref{ass:regression}, since $\mathbb E[\xi\mid X=x]=0$ and $\mathbb E[\xi^2\mid X=x]=\varsigma_\xi^2\exp(-2x^2)\le\varsigma_\xi^2$.

\paragraph{Target regularity.}
The function $f(x)=\exp(-x^2)$ satisfies $\|f\|_\infty=1$ and $f'(x)=-2xe^{-x^2}$, giving $\|f\|_2^2=\|f'\|_2^2=\sqrt{\pi/2}$ and $\|f\|_{\mathcal W^{1,2}}^2=\sqrt{2\pi}$. By \cref{lem:fourier-facts} and $(1+\xi^2)^s\le1+\xi^2$, $f$ satisfies \eqref{eq:regression-target-bounds} for each $0<s\le1$ with $B=1$ and a corresponding finite $L$.

\paragraph{Integrated weighted second moment.}
Here $m_{2,f}(t)=\mathbb E[Y^2\mid X=t]=(1+\varsigma_\xi^2)\exp(-2t^2)$. For $\nu\ge1$, $|x-t|\le\nu^{-1}\le1$ implies $|t^2-x^2|\le2|t|+1$, so
\[
  \chi_\nu(t)
  =\sup_{|x-t|\le\nu^{-1}}\frac{q(x)}{q(t)}
  =\sup_{|x-t|\le\nu^{-1}}\exp\left\{\frac{t^2-x^2}{2}\right\}
  \le\exp\left\{|t|+\frac12\right\}.
\]
Since $-2t^2+|t|\le-t^2+1/4$, it follows that
\[
  \sup_{\nu\ge1}
  \int_{\mathbb R} m_{2,f}(t)\chi_\nu(t)\,\mathrm d t
  \le (1+\varsigma_\xi^2)e^{1/2}\int_{\mathbb R}\exp\{-2t^2+|t|\}\,\mathrm d t
  \le (1+\varsigma_\xi^2)e^{3/4}\sqrt\pi<\infty,
\]
verifying \cref{ass:finite-energy}.

\paragraph{Interpretation of the estimator comparison.}
For this model, $f/q=2\pi q$ and
\[
 \mathbb E[(Y/q(X))^2\mid X=t]
 =(1+\varsigma_\xi^2)\frac{f(t)^2}{q(t)^2}
 =\frac{17}{16}(2\pi)^2q(t)^2.
\]
Thus the conditional second moment of the inverse-density-weighted response decays to zero in the low-density tails discarded by the density-threshold oracle estimator.

Conditionally on the training covariates, the weights of the local average sum to one wherever the denominator floor is inactive. If $f$ is constant over the kernel neighbourhood, the conditional expectation of the local average equals that constant, regardless of fluctuations in the empirical kernel mass. The conditional expectation of the unclipped full-density candidate estimator at a fixed inverse scale $\nu$ is then that constant times
\[
 \frac{1}{\lfloor n/2\rfloor}\sum_{i=1}^{\lfloor n/2\rfloor}
 \frac{\tau_{u,\nu}(x-X_i)}{q(X_i)}.
\]
These observations motivate the interpretation in \cref{sec:numerical}; they do not establish an ordering of the three prediction risks.


\end{document}